\documentclass[11pt,a4paper]{article}
\usepackage[utf8]{inputenc}
\usepackage[T1]{fontenc}
\usepackage{lmodern}
\usepackage[a4paper,margin=24mm]{geometry}
\usepackage{amsmath,amssymb,amsthm}
\usepackage{enumitem}
\usepackage{xcolor}
\usepackage[authoryear,round]{natbib}
\setcitestyle{aysep={},yysep={,},notesep={, }}
\usepackage[colorlinks=true,linkcolor=blue,citecolor=blue,urlcolor=blue]{hyperref}

\theoremstyle{plain}
\newtheorem{theorem}{Theorem}[section]
\newtheorem{proposition}[theorem]{Proposition}
\newtheorem{lemma}[theorem]{Lemma}
\newtheorem{corollary}[theorem]{Corollary}
\theoremstyle{definition}
\newtheorem{assumption}[theorem]{Assumption}
\newtheorem{definition}[theorem]{Definition}
\theoremstyle{remark}
\newtheorem{remark}[theorem]{Remark}
\numberwithin{equation}{section}

\newcommand{\R}{\mathbb{R}}

\newcommand{\T}{\mathbb{T}}
\newcommand{\E}{\mathbb{E}}
\renewcommand{\P}{\mathbb{P}}
\newcommand{\F}{\mathcal{F}}
\newcommand{\Tc}{\mathcal{T}}
\newcommand{\dd}{\mathrm{d}}
\DeclareMathOperator{\diam}{diam}
\renewcommand{\div}{\operatorname{div}}
\newcommand{\expt}{\varrho}

\title{Convergence of explicit finite volume schemes for stochastic scalar conservation laws with superlinear flux and linearly growing multiplicative noise}
\author{Sylvain Dotti\thanks{Université de La Réunion, Saint-Denis, La Réunion, France. \texttt{sylvain.dotti@univ-reunion.fr}. ORCID: \href{https://orcid.org/0000-0003-1851-8134}{0000-0003-1851-8134}.}}
\date{\today}

\begin{document}
\maketitle

\begin{abstract}
Explicit finite volume schemes for conservation laws are stable under a Courant--Friedrichs--Lewy (CFL) condition involving the Lipschitz constant of the flux on the range of the numerical solution. For stochastic scalar conservation laws with locally Lipschitz fluxes of polynomial growth, including the Burgers flux, and linearly growing multiplicative noise, such as $u\,\dd W$, with coefficients neither bounded nor compactly supported, no pathwise $L^\infty$ bound is available for the numerical solution, so a deterministic CFL condition cannot be imposed directly. We overcome this obstruction by truncating the arguments of the monotone numerical fluxes at a level $\lambda_\delta=h^{-\varrho}\to+\infty$. Under $\Delta t\le c\,h^{1+\gamma}$, $\gamma>0$, the truncated scheme satisfies a deterministic CFL condition and has mesh-uniform moments of all orders. A union bound over cells and time steps shows that the truncation level is reached with probability tending to zero, so the truncated and original schemes coincide with probability tending to one. The truncated scheme converges to the unique kinetic solution of the Cauchy problem in $L^p(\Omega\times\T^N\times(0,T))$ for every $p<\infty$, while the original scheme converges to the same solution in probability. The argument also provides a constructive proof of existence of a kinetic solution to the Cauchy problem, in the every-time sense, and is a hyperbolic counterpart of truncated and tamed explicit schemes for stochastic differential equations and parabolic stochastic partial differential equations.
\end{abstract}



\section{Introduction}\label{sec:intro}

\subsection{An explicit scheme without \texorpdfstring{$L^\infty$}{L-infinity} bound}

We consider the stochastic scalar conservation law
\begin{equation}\label{eq:main}
\dd u+\div\big(A(u)\big)\,\dd t=\Phi(u)\,\dd W(t),\qquad x\in\T^N,\ t\in(0,T),\qquad u(\cdot,0)=u_0,
\end{equation}
where $W=\sum_{k\ge1}\beta_k e_k$ is a cylindrical Wiener process on a separable Hilbert space $H$ and $\Phi(u)e_k=g_k(\cdot,u)$. A typical example is the stochastic Burgers equation
\begin{equation}\label{eq:burgers}
\dd u+\partial_x\Big(\frac{u^2}2\Big)\,\dd t=\sigma u\,\dd\beta(t),\qquad x\in\T,
\end{equation}
where the flux grows quadratically and the noise coefficient grows linearly. The Burgers flux is the representative superlinear example emphasized in the title, while our results apply more generally to locally Lipschitz fluxes of polynomial growth (Assumption~\ref{ass:flux}), including globally Lipschitz ones. Our aim is to prove the convergence of a fully explicit finite volume discretization of~\eqref{eq:main}, based on monotone numerical fluxes and Brownian increments; see~\eqref{eq:scheme}.

For deterministic conservation laws, the stability of such schemes rests on a CFL condition of the form
\begin{equation}\label{eq:CFL-intro}
\Delta t_n\,\frac{|\partial K|}{|K|}\,L_A(M)\le1-\theta,
\end{equation}
where $L_A(M)$ is the Lipschitz constant of the numerical fluxes on $[-M,M]$ and $M$ bounds the numerical solution. Condition~\eqref{eq:CFL-intro} makes each time step a monotone map, from which the $L^\infty$, $L^1$-contraction and entropy estimates follow. In the deterministic case, the maximum principle gives $M=\|u_0\|_{L^\infty}$, and~\eqref{eq:CFL-intro} is a deterministic condition on $\Delta t_n/h$. If the flux is globally Lipschitz, $L_A$ does not depend on $M$ and the difficulty disappears as well.

With a superlinear flux and a multiplicative noise of linear growth, neither argument is available. Already without flux, in~\eqref{eq:burgers} with $A=0$, the scheme reduces in each cell to $v^{n+1}_K=v^n_K\,(1+\sigma\Delta\beta^n)$, whose values are not bounded almost surely: only moments of finite order are controlled. Hence the constant $L_A(M)$ in~\eqref{eq:CFL-intro} is random and unbounded, and no deterministic time step ensures that the scheme is monotone for every realization. This is precisely the obstacle that was left open in \citet{DV2019}, where convergence is proved for a noise with compact support, which keeps the numerical solution in a fixed interval: \emph{``the Courant--Friedrichs--Lewy (CFL) condition depends effectively on the $L^\infty$-norm of the numerical approximation [\dots] We do not know how to control this $L^\infty$-norm''}.

The same phenomenon is well known for stochastic differential equations: the explicit Euler--Maruyama scheme may have divergent moments when the coefficients grow superlinearly \citep{HJK2011}, and explicit schemes are recovered by modifying the coefficients, either by taming \citep{HJK2012} or by truncating their arguments at a level that tends to infinity as the step size tends to zero \citep{Mao2015}. This strategy has been extended to parabolic stochastic partial differential equations with superlinear nonlinearities, such as the viscous stochastic Burgers equation \citep{BJ2019,JSW2019,HL2022}. The present paper develops an analogue of it for hyperbolic stochastic partial differential equations, where the superlinearity sits in a differential operator and the instability takes the form of a loss of monotonicity.

\subsection{Main idea and results}

We replace a pathwise uniform $L^\infty$-control of the numerical approximation by a high-probability control, derived from moments of arbitrary finite order. We truncate the arguments of the numerical fluxes at the level
\[
\lambda_\delta=h^{-\expt}\longrightarrow+\infty
\]
(Section~\ref{sec:truncation}). The truncated numerical fluxes are globally Lipschitz, with a constant $L_\delta\le C(1+h^{-q\expt})$ which blows up in a controlled way (Lemma~\ref{lem:truncflux}). The time-step condition
\[
\Delta t_n\le c_0h^{1+\gamma},\qquad\gamma>0,
\]
slightly stronger than the standard CFL condition, then ensures the stability of the truncated scheme for every realization (Lemma~\ref{lem:CFL}). The truncation is only a tool for the analysis, and our results can be summarized as follows.
\begin{enumerate}[label=\rm(\roman*)]
\item \emph{Moments.} The truncated scheme has moments of all orders, uniformly with respect to the discretization parameters, including moments with the supremum in time inside the expectation (Proposition~\ref{prop:moments} and Lemma~\ref{lem:sup-moments}).
\item \emph{The truncation is invisible with high probability.} By a union bound over the $O(h^{-N})$ cells and the $O(h^{-\kappa})$ time steps, the probability that the truncated scheme ever reaches the level $\lambda_\delta$ tends to zero as $h\to0$ (Proposition~\ref{prop:bad}). The first index at which the truncated scheme crosses the level $\lambda_\delta$ is a discrete stopping time, up to which the truncated and the original schemes coincide (Lemma~\ref{lem:coincide}). No comparison principle is needed, which allows a multiplicative noise depending on $x$ and $u$.
\item \emph{Convergence.} The truncated scheme converges in $L^p(\Omega\times\T^N\times(0,T))$ for every $p\in[1,+\infty)$ to the unique solution of~\eqref{eq:main} in the kinetic sense of Definition~\ref{def:solution} (Theorem~\ref{th:truncated}), and the original scheme converges to the same solution in probability (Theorem~\ref{th:main}).
\end{enumerate}

Two points of the proof deserve to be mentioned. First, since $L_\delta\to+\infty$, the dependence on the Lipschitz constant of the numerical fluxes must be tracked in all consistency estimates. It turns out that $L_\delta$ only enters through a term of order $L_\delta h$, coming from the numerical boundary terms and the weak $BV$ estimate, while the other consistency errors only involve the physical flux on the support of the test functions, where the truncation is inactive (Lemma~\ref{lem:dependence-L}); the choice of $\expt$ makes $L_\delta h\to0$. Second, since the noise coefficients evaluated at the numerical solution are no longer bounded, the stochastic consistency estimates have to be revisited (Section~\ref{sec:LG}). The mixed terms, where a noise coefficient evaluated at the numerical solution multiplies a test function evaluated at its stochastic interpolation, are handled by an elementary localization argument which exploits the compact support of the test functions in the kinetic variable (Lemma~\ref{lem:loc}).

The price to pay for these results is the condition $\Delta t\le c\,h^{1+\gamma}$ instead of $\Delta t\le c\,h$, and convergence in probability instead of convergence in $L^p(\Omega)$ for the original scheme. Whether the moments of the original scheme may actually blow up, as for the explicit Euler--Maruyama scheme \citep{HJK2011}, is an open question.

\subsection{Related works}

\paragraph{The Cauchy problem.} The study of stochastic scalar conservation laws requires a notion of solution adapted both to the discontinuities in space and to the stochastic term in time. Feng and Nualart~\citeyearpar{FN2008} introduced stochastic entropy solutions, proved their uniqueness in any dimension and their existence in one space dimension. Existence in any dimension was obtained by Chen, Ding and Karlsen~\citeyearpar{CDK2012}, using $BV$ estimates for the vanishing viscosity approximations, and by Bauzet, Vallet and Wittbold~\citeyearpar{BVW2012} by means of Young measures. Debussche and Vovelle~\citeyearpar{DV2010} introduced kinetic solutions, which are well suited to noises of linear growth; a Bhatnagar--Gross--Krook approximation was studied by Hofmanová~\citeyearpar{Hof2015}, and a weak-in-time formulation by Biswas and Majee~\citeyearpar{BM2014}. In \citet{DV2018}, a kinetic formulation holding at every time $t$ was used to build an abstract framework: uniqueness is proved, and the convergence of any sequence of approximate solutions satisfying suitable moment, consistency and tightness estimates is reduced to the verification of these estimates. The relevance of a formulation which is not weak in time is discussed in \citet{Dotti2023}.

\paragraph{Numerical approximation.} Finite volume methods rely directly on the conservative structure of the equation and on monotone numerical fluxes. After the splitting method of Holden and Risebro~\citeyearpar{HR1997} in one space dimension, semi-discrete finite volume schemes were studied by Kröker and Rohde~\citeyearpar{KR2012}. Bauzet, Charrier and Gallouët proved the convergence of explicit flux-splitting~\citeyearpar{BCG2016a} and monotone~\citeyearpar{BCG2016b} finite volume schemes towards the stochastic entropy solution, and Bauzet, Castel and Charrier~\citeyearpar{BCC2020} used a finite volume approximation to prove existence and uniqueness for general fluxes depending on $(t,x)$; see also \citet{FGH2018} for a $Q$-Brownian motion. For Lévy noise, the convergence of a flux-splitting finite volume scheme was proved by Majee~\citeyearpar{Majee2018}, and a rate of convergence $O(\sqrt{\Delta x})$ for a semi-discrete finite difference scheme by Koley, Majee and Vallet~\citeyearpar{KMV2018}. A kinetic formulation of the explicit finite volume scheme was given in \citet{DV2019}, for a compactly supported noise, and an additive noise was treated in \citet{Dotti2024} by a truncation on the sample-time space relying on a comparison principle with constants, which is not available for a multiplicative noise. To our knowledge, all convergence results for explicit schemes for~\eqref{eq:main} assume either a globally Lipschitz flux or a noise which keeps the solution in a bounded interval. For instance, the flux is assumed to be globally Lipschitz in \citet{BCG2016b,BCC2020}, and it is noticed in \citet[Remark~2.1]{BCC2020} that a locally Lipschitz flux such as Burgers' one can be treated when the noise coefficient is compactly supported and $u_0\in L^\infty$, since the solution is then bounded. Moreover, the noise coefficient is assumed to be bounded in \citet{BCG2016b,BCC2020,DV2019}, whereas only its linear growth is assumed here. In a related but parabolic setting, Boyaval, Martel and Reygner~\citeyearpar{BMR2022} approximate the invariant measure of a viscous stochastic conservation law with a locally Lipschitz flux of polynomial growth, by a finite volume scheme with a split-step backward Euler method in time.

\paragraph{Explicit schemes with superlinear coefficients.} For stochastic differential equations, Hutzenthaler, Jentzen and Kloeden showed that the explicit Euler--Maruyama scheme may diverge in the strong sense when the drift grows superlinearly \citep{HJK2011}, and proposed a tamed explicit scheme which converges \citep{HJK2012}. Mao~\citeyearpar{Mao2015} introduced the truncated Euler--Maruyama method, in which the arguments of the coefficients are truncated at a level which tends to infinity as the step size tends to zero. Explicit schemes with truncated or tamed nonlinearities have then been developed for parabolic stochastic partial differential equations: Becker and Jentzen~\citeyearpar{BJ2019} analysed nonlinearity-truncated Euler-type approximations of stochastic Ginzburg--Landau equations, Jentzen, Salimova and Welti~\citeyearpar{JSW2019} proved the strong convergence of explicit space-time discrete approximations of the stochastic Burgers equation with additive space-time white noise, and Hutzenthaler and Link~\citeyearpar{HL2022} obtained strong convergence rates for stochastic Burgers equations with multiplicative trace-class noise. These works rely on the smoothing effect of the Laplacian and on spectral Galerkin discretizations. In the absence of viscosity, the solutions of~\eqref{eq:main} are discontinuous and no such smoothing is available, which is why we work in the kinetic framework of \citet{DV2018} and obtain convergence without rate. Our truncated scheme follows the same principle as \citet{Mao2015,BJ2019}. The difference is that the superlinear term is here a nonlinear flux, so that the relevant stability property is the monotonicity of the scheme, and that the truncation level has to be tied to the mesh size through a union bound over all cells, which is where the condition $\Delta t\le c\,h^{1+\gamma}$ comes from.

\subsection{Existence for the Cauchy problem}

Combined with the uniqueness result of \citet{DV2018}, extended to the present assumptions in Proposition~\ref{prop:extended-uniqueness}, Theorem~\ref{th:main} yields the existence of a solution to~\eqref{eq:main} in the sense of Definition~\ref{def:solution}, obtained as the limit of an explicit finite volume scheme, without any regularization of the equation. Existence results are available for other notions of solution \citep{FN2008,CDK2012,BVW2012,DV2010,Hof2015,BCC2020}, whose defining formulations differ from the every-time kinetic formulation of Definition~\ref{def:solution}. In \citet[Section~5]{DV2018}, the application of the abstract convergence theorem to the vanishing viscosity and Bhatnagar--Gross--Krook approximations is only outlined, and \citet{DV2019} verifies its assumptions for the finite volume method under a compactly supported noise. To the best of our knowledge, the present work is the first to verify in full, for a finite volume approximation under linearly growing noise, the moment, consistency and tightness conditions required by the every-time kinetic framework of \citet{DV2018}.

\subsection{Mathematical framework and assumptions}

Throughout the paper, $\T^N$ is the $N$-dimensional torus, $T>0$ is a fixed final time, and $(\beta_k)_{k\ge1}$ are independent real Brownian motions on a filtered probability space $(\Omega,\F,\P,(\F_t)_{t\ge0})$ satisfying the usual conditions. The initial datum is deterministic and bounded, $u_0\in L^\infty(\T^N)$. The flux $A$ is of class $C^2$, with $|A'(\xi)|\le C_A(1+|\xi|^q)$ for some $q\ge1$ (Assumption~\ref{ass:flux}). The noise coefficients $g_k$ satisfy the regularity condition of \citet{DV2019}, without the bound $0\le H\le1$ on its modulus (so that Lipschitz coefficients such as $g_k(x,u)=\sigma_k u$ are allowed), and the linear growth bound $G^2(x,u)\le D_0(1+|u|^2)$; in particular, they are neither assumed to be bounded nor compactly supported (Assumption~\ref{ass:noise}). The numerical fluxes are monotone, consistent, conservative and locally Lipschitz, with a Lipschitz constant on $[-M,M]$ bounded by $C_L(1+M^q)$ (Assumption~\ref{ass:numflux}). The mesh is regular, of size $h$, and the time steps satisfy $c_1h^\kappa\le\Delta t_n\le c_0h^{1+\gamma}$ (Assumption~\ref{ass:mesh}). The precise statements, together with the notion of solution (Definition~\ref{def:solution}) and the uniqueness result of \citet{DV2018} and its extension (Theorem~\ref{th:uniqueness} and Proposition~\ref{prop:extended-uniqueness}), are given in Section~\ref{sec:setting}.

\subsection{Organization of the paper}

Section~\ref{sec:setting} states the assumptions and recalls the finite volume scheme of \citet{DV2019}. In Section~\ref{sec:truncation}, we introduce the truncated scheme, prove that it satisfies the CFL condition for every realization, and show that it coincides with the original scheme up to a discrete stopping time. Section~\ref{sec:moments} is devoted to uniform moment estimates of all orders for the truncated scheme, including moments uniform in time. In Section~\ref{sec:bad}, we deduce that the truncation is inactive with probability tending to one. Section~\ref{sec:truncated} proves the convergence of the truncated scheme, by tracking the dependence on $L_\delta$ in the estimates of \citet{DV2019}, by adapting these estimates to a noise of linear growth (Section~\ref{sec:LG}), and by applying the convergence theorem of \citet{DV2018}. Finally, Section~\ref{sec:main} states and proves the convergence in probability of the original scheme, and compares it with previous results.

\section{Setting and assumptions}\label{sec:setting}

\begin{assumption}[Flux]\label{ass:flux}
$A\in C^2(\R;\R^N)$ and $a:=A'$ satisfies $|a(\xi)|\le C_A(1+|\xi|^q)$ for some $q\ge1$ (together with the polynomial growth assumption on $a'$ of \citealt{DV2018}).
\end{assumption}

\begin{assumption}[Noise]\label{ass:noise}
The functions $g_k$ are continuous on $\T^N\times\R$ and satisfy the regularity condition \citep[(1.3)]{DV2019}
\begin{equation}\label{eq:noise-reg}
\sum_{k\ge1}|g_k(x,u)-g_k(y,v)|^2\le D_1\big(|x-y|^2+|u-v|\,H(|u-v|)\big),\qquad x,y\in\T^N,\ u,v\in\R,
\end{equation}
where $H$ is a continuous nondecreasing function on $\R_+$ such that $H(0)=0$ and
\begin{equation}\label{eq:H-growth}
H(r)\le C_H(1+r),\qquad r\ge0,\qquad\text{so that}\qquad |u-v|\,H(|u-v|)\le C_H\big(|u-v|+|u-v|^2\big)
\end{equation}
(this modulus is denoted by $h$ in \citealt{DV2018,DV2019}; we write $H$ to avoid any confusion with the mesh size). In \citet{DV2018,DV2019}, the stronger assumption $0\le H\le1$ is made. It excludes Lipschitz coefficients, for instance $g_k(x,u)=\sigma_ku$ with $\sum_k\sigma_k^2<\infty$, which satisfy~\eqref{eq:noise-reg} with $H(r)=r$; we explain in Proposition~\ref{prop:extended-uniqueness} why it can be dropped. Moreover,
\begin{equation}\label{eq:G2}
G^2(x,u):=\sum_{k\ge1}|g_k(x,u)|^2\le D_0(1+|u|^2),\qquad x\in\T^N,\ u\in\R .
\end{equation}
This is the linear growth condition \citep[(1.2)]{DV2019}, which is the natural assumption for the Cauchy problem \citep{DV2010,DV2018}. We do \emph{not} assume that the $g_k$ are bounded, nor that the $g_k(x,\cdot)$ are compactly supported.
\end{assumption}

\begin{assumption}[Initial datum]\label{ass:u0}
The initial datum $u_0$ is deterministic and $u_0\in L^\infty(\T^N)$.
\end{assumption}

\begin{assumption}[Mesh]\label{ass:mesh}
$\Tc$ is a mesh of $\T^N$ with $\diam(K)\le h$, $\alpha_N h^N\le|K|$ and $|\partial K|\le h^{N-1}/\alpha_N$ for all $K\in\Tc$. The time steps $\Delta t_n=t_{n+1}-t_n$, $0\le n<N_T$, satisfy, for some $c_0,c_1>0$, $\gamma>0$ and $\kappa\ge1+\gamma$,
\begin{equation}\label{eq:dt}
c_1h^{\kappa}\le\Delta t_n\le c_0h^{1+\gamma}.
\end{equation}
We write $\delta=(h,(\Delta t_n))$ and $|\delta|=\max(h,\sup_n\Delta t_n)$. The lower bound in~\eqref{eq:dt} is only used to control the number of time steps, $N_T\le T/(c_1h^\kappa)$.
\end{assumption}

\begin{assumption}[Numerical fluxes]\label{ass:numflux}
For $K\in\Tc$ and $L\in\mathcal N(K)$, the numerical flux $A_{K\to L}$ is
monotone ($A_{K\to L}(v,w)$ is nondecreasing in $v$ and nonincreasing in $w$),
consistent ($A_{K\to L}(v,v)=\int_{K|L}A(v)\cdot n_{K,L}\,\dd\sigma$),
conservative ($A_{K\to L}(v,w)=-A_{L\to K}(w,v)$),
and locally Lipschitz: for $M\ge0$ and $v,v',w,w'\in[-M,M]$,
\[
|A_{K\to L}(v,w)-A_{K\to L}(v',w')|\le|K|L|\,L_A(M)\,(|v-v'|+|w-w'|),
\]
where $M\mapsto L_A(M)$ is nondecreasing and $L_A(M)\le C_L(1+M^q)$.
\end{assumption}

\paragraph{Notion of solution.} We recall the notion of solution introduced in \citet{DV2018}, see also \citet[Definition~2.2]{DV2019}. Its characteristic feature is that the kinetic formulation holds at \emph{every} time $t$, and not only in the sense of distributions in time.

\begin{definition}[Solution in the sense of \citet{DV2018}]\label{def:solution}
Let $u_0\in L^\infty(\T^N)$. An $L^1(\T^N)$-valued stochastic process $(u(t))_{t\in[0,T]}$ is a solution to~\eqref{eq:main} with initial datum $u_0$ if $u$ and $f:=\mathbf 1_{u>\xi}$ satisfy:
\begin{enumerate}[label=\rm(\roman*),nosep]
\item $u\in L^1_{\mathcal P}(\T^N\times[0,T]\times\Omega)$, where $\mathcal P$ denotes the predictable $\sigma$-algebra;
\item for all $\varphi\in C^\infty_c(\T^N\times\R)$, almost surely, $t\mapsto\langle f(t),\varphi\rangle$ is càdlàg;
\item for all $p\in[1,+\infty)$, there exists $C_p\ge0$ such that $\E\sup_{t\in[0,T]}\|u(t)\|_{L^p(\T^N)}^p\le C_p$;
\item there exists a random measure $m$, that is, a map from $\Omega$ to the set of nonnegative bounded Borel measures on $\T^N\times[0,T]\times\R$ such that $\langle m,\phi\rangle$ is a random variable for every bounded continuous function $\phi$, satisfying $\E\,m(\T^N\times[0,T]\times\R)<+\infty$, such that, for all $\varphi\in C^\infty_c(\T^N\times\R)$ and all $t\in[0,T]$, almost surely,
\begin{multline*}
\langle f(t),\varphi\rangle=\langle f_0,\varphi\rangle+\int_0^t\langle f(s),a(\xi)\cdot\nabla_x\varphi\rangle\,\dd s+\sum_{k\ge1}\int_0^t\!\!\int_{\T^N}g_k(x,u(x,s))\,\varphi(x,u(x,s))\,\dd x\,\dd\beta_k(s)\\
+\frac12\int_0^t\!\!\int_{\T^N}\partial_\xi\varphi(x,u(x,s))\,G^2(x,u(x,s))\,\dd x\,\dd s-m(\partial_\xi\varphi)([0,t]),
\end{multline*}
where $f_0(x,\xi)=\mathbf 1_{u_0(x)>\xi}$ and $a=A'$.
\end{enumerate}
\end{definition}

\begin{theorem}[Uniqueness and reduction]\label{th:uniqueness}
The following result is \citet[Theorem~3.2]{DV2018}. Let $u_0\in L^\infty(\T^N)$, and assume~\eqref{eq:noise-reg} with $0\le H\le1$, and~\eqref{eq:G2}. Then there is at most one solution to~\eqref{eq:main} with initial datum $u_0$ in the sense of Definition~\ref{def:solution}, and a generalized solution with an initial datum at equilibrium is at equilibrium.
\end{theorem}

In \citet{DV2018}, the bound $0\le H\le1$ is part of the assumption~(1.4), which is our~\eqref{eq:noise-reg}; the linear growth condition~(1.3) of \citet{DV2018} is our~\eqref{eq:G2}. Since we only assume~\eqref{eq:H-growth}, Theorem~\ref{th:uniqueness} cannot be applied as such, and we prove that its conclusions, as well as the convergence theorem of \citet{DV2018}, remain valid.

\begin{proposition}[Extension of the uniqueness and reduction properties]\label{prop:extended-uniqueness}
Let $u_0\in L^\infty(\T^N)$, and assume~\eqref{eq:noise-reg} with $H$ continuous, nondecreasing and $H(0)=0$ (no global upper bound on $H$ is required), and~\eqref{eq:G2}. Then the conclusions of \citet[Theorem~3.2 and Corollary~3.3]{DV2018} remain valid; in particular, the conclusions of Theorem~\ref{th:uniqueness} hold. Consequently, the convergence theorem for approximate generalized solutions \citep[Theorem~4.15]{DV2018} also remains valid.
\end{proposition}

\begin{proof}
\emph{Step 1: where $H$ enters in \citet{DV2018}.} The assumption~(1.4) of \citet{DV2018} is invoked only in the doubling of variables \citep[Proposition~3.1]{DV2018}, in the proofs of \citet[Theorem~3.2 and Corollary~3.3]{DV2018}, which rely on this proposition, in \citet[Theorem~3.4]{DV2018} ($L^\infty$ bounds under a compactly supported noise, which we do not use), and in the applications of \citet[Section~5]{DV2018}. The convergence results of \citet[Section~4]{DV2018} use the continuity of the $g_k$, the linear growth condition~(1.3), and \citet[Theorem~3.2]{DV2018} through its conclusions only (identification of the limit and Gyöngy--Krylov argument). Moreover, in \citet[Proposition~3.1]{DV2018}, $H$ only enters through the term
\[
I_\psi=\frac12\int_{(\T^N)^2}\rho(x-y)\,\E\int_0^t\!\!\int_{\R^2}\psi(\xi-\zeta)\sum_{k\ge1}|g_k(x,\xi)-g_k(y,\zeta)|^2\,\dd\nu^1_{x,s}\otimes\nu^2_{y,s}(\xi,\zeta)\,\dd s\,\dd x\,\dd y,
\]
where $\rho\in C^\infty(\T^N)$ and $\psi\in C^\infty_c(\R)$ are nonnegative and $\nu^1,\nu^2$ are Young measures, that is, families of probability measures. It is therefore enough to check that $I_\psi$ is finite and that the estimate of $I_\psi$ used in the proof of \citet[Theorem~3.2]{DV2018} holds without the bound $H\le1$.

\emph{Step 2: finiteness of $I_\psi$} \citep[Remark~3.1]{DV2018}. If $\psi$ vanishes outside $[-R_\psi,R_\psi]$, then $|\xi-\zeta|\le R_\psi$ on the support of the integrand, so that $|\xi-\zeta|H(|\xi-\zeta|)\le R_\psi H(R_\psi)$, since $H$ is nondecreasing. Hence, by~\eqref{eq:noise-reg},
\[
I_\psi\le\frac{tD_1}2\,\|\psi\|_{L^\infty}\Big(\int_{\T^N}\rho(z)|z|^2\,\dd z+R_\psi H(R_\psi)\,\|\rho\|_{L^1(\T^N)}\Big)<+\infty .
\]

\emph{Step 3: estimate of $I_\psi$ in the uniqueness proof} \citep[proof of Theorem~3.2]{DV2018}, see also \citet[(2.67)]{DottiThesis} for the detailed computation in the multiplicative case. Take $\rho=\rho_\varepsilon=\varepsilon^{-N}\bar\rho(\cdot/\varepsilon)$ and $\psi=\psi_\delta=\delta^{-1}\bar\psi(\cdot/\delta)$, where $\bar\rho$ and $\bar\psi$ are smooth probability densities, $\bar\psi$ being supported in $(0,1)$. On the support of $\psi_\delta(\xi-\zeta)$, we have $0<\xi-\zeta<\delta$, hence, $H$ being nondecreasing,
\[
\psi_\delta(\xi-\zeta)\,|\xi-\zeta|\,H(|\xi-\zeta|)=\frac{\xi-\zeta}\delta\,\bar\psi\Big(\frac{\xi-\zeta}\delta\Big)H(|\xi-\zeta|)\le C_\psi\,H(\delta),\qquad C_\psi:=\sup_{s\in(0,1)}|s\bar\psi(s)|,
\]
and therefore
\[
I_\psi\le\frac{tD_1}2\Big(\|\bar\psi\|_{L^\infty}\,\frac{\varepsilon^2}{\delta}\int_{\R^N}\bar\rho(z)|z|^2\,\dd z+C_\psi\,H(\delta)\Big).
\]
This is the estimate used in \citet{DV2018}: only $H(\delta)\to0$ as $\delta\to0$ is needed when one lets first $\varepsilon\to0$ and then $\delta\to0$.

\emph{Step 4: conclusion.} By Steps 2 and 3, the proofs of \citet[Proposition~3.1, Theorem~3.2 and Corollary~3.3]{DV2018} hold verbatim under the present assumptions. Inspection of the proof of \citet[Theorem~4.15]{DV2018} shows that the assumption $H\le1$ is not otherwise used; only the uniqueness and reduction conclusions established above enter the identification of the limit and the Gyöngy--Krylov argument. Hence \citet[Theorem~4.15]{DV2018} remains valid as well.
\end{proof}

The reduction property, combined with the stability of approximate generalized solutions \citep[Theorem~4.15]{DV2018} (see also its formulation as \citealt[Theorem~2.2]{DV2019}), shows that existence follows from the construction of a sequence of approximate generalized solutions satisfying the bounds \citep[(2.10)--(2.12)]{DV2019}. This is how existence is obtained in the present paper. In the numerical analysis of \citet{DV2019}, the bound $H\le1$ is used only in \citet[(6.37)]{DV2019}, in the form $\sum_k|g_k(x,v)-g_k(x,v')|^2\le D_1|v-v'|$; this estimate is replaced here by~\eqref{eq:H-growth} in the proof of Proposition~\ref{prop:LG}.

\paragraph{The scheme.} With $g_{k,K}(v):=\frac1{|K|}\int_Kg_k(x,v)\,\dd x$, $v^0_K:=\frac1{|K|}\int_Ku_0$, and $\Delta\beta^n_k:=\beta_k(t_{n+1})-\beta_k(t_n)$, the scheme of \citet{DV2019} reads
\begin{equation}\label{eq:scheme}
v^{n+1}_K=v^n_K-\frac{\Delta t_n}{|K|}\sum_{L\in\mathcal N(K)}A_{K\to L}(v^n_K,v^n_L)+\sum_{k\ge1}g_{k,K}(v^n_K)\,\Delta\beta^n_k .
\end{equation}
Each $v^n=(v^n_K)_K$ is $\F_{t_n}$-measurable. By Jensen's inequality, $G^2_K(v):=\sum_k|g_{k,K}(v)|^2\le D_0(1+|v|^2)$ and, by~\eqref{eq:noise-reg}, $\sum_k|g_{k,K}(\xi)-g_k(x,\xi)|^2\le D_1h^2$ for $x\in K$ and $\xi\in\R$ (cf. \citealt[(3.10)]{DV2019}).

\section{The truncated scheme}\label{sec:truncation}

Fix $\theta\in(0,1)$ and set
\begin{equation}\label{eq:lambda}
\expt:=\min\Big(\frac{\gamma}{4q},\,\expt_0\Big),\qquad \lambda_\delta:=h^{-\expt},\qquad S_\delta(s):=\max\big(-\lambda_\delta,\min(\lambda_\delta,s)\big),
\end{equation}
where $\expt_0>0$ is the exponent required in Section~\ref{sec:truncated}. The \emph{truncated numerical fluxes} are
\[
A^\delta_{K\to L}(v,w):=A_{K\to L}\big(S_\delta(v),S_\delta(w)\big),
\]
and the \emph{truncated scheme} $(\tilde v^n)$ is~\eqref{eq:scheme} with $A_{K\to L}$ replaced by $A^\delta_{K\to L}$, the same initial data and the same noise term $\sum_kg_{k,K}(\tilde v^n_K)\Delta\beta^n_k$.

\begin{lemma}[Truncated fluxes]\label{lem:truncflux}
The fluxes $A^\delta_{K\to L}$ are monotone, conservative, consistent with the flux $A_\delta:=A\circ S_\delta$, and globally Lipschitz:
\[
|A^\delta_{K\to L}(v,w)-A^\delta_{K\to L}(v',w')|\le|K|L|\,L_\delta\,(|v-v'|+|w-w'|),\qquad L_\delta:=L_A(\lambda_\delta)\le C_L(1+h^{-q\expt}).
\]
\end{lemma}
\begin{proof}
$S_\delta$ is nondecreasing and $1$-Lipschitz with values in $[-\lambda_\delta,\lambda_\delta]$; composing a monotone, conservative, consistent flux with $S_\delta$ in both arguments preserves these three properties, consistency being now with $A\circ S_\delta$. The Lipschitz bound follows from Assumption~\ref{ass:numflux} with $M=\lambda_\delta$ and from $|S_\delta(v)-S_\delta(v')|\le|v-v'|$.
\end{proof}

\begin{lemma}[CFL condition]\label{lem:CFL}
There exists $h_0>0$, depending only on $c_0,C_L,\alpha_N,\theta,\gamma,q$, such that for $h\le h_0$,
\begin{equation}\label{eq:CFL}
\Delta t_n\le(1-\theta)\frac{\alpha_N^2}{2L_\delta}\,h,\qquad 0\le n<N_T,
\end{equation}
which is the CFL condition~(4.29) of \citet{DV2019} with $L_A$ replaced by $L_\delta$. In particular $\Delta t_n\frac{|\partial K|}{|K|}L_\delta\le\frac{1-\theta}2$.
\end{lemma}
\begin{proof}
For $h\le1$, $L_\delta\le2C_Lh^{-q\expt}$, so~\eqref{eq:CFL} holds as soon as $c_0h^{1+\gamma}\le(1-\theta)\alpha_N^2h^{1+q\expt}/(4C_L)$, that is $h^{\gamma-q\expt}\le(1-\theta)\alpha_N^2/(4C_Lc_0)$. Since $q\expt\le\gamma/4$, the exponent $\gamma-q\expt\ge3\gamma/4$ is positive. The last claim uses $|\partial K|/|K|\le1/(\alpha_N^2h)$.
\end{proof}

\begin{remark}[On the choice of $\expt$]
The CFL condition~\eqref{eq:CFL} only requires $q\expt<\gamma$, and the consistency condition $L_\delta h\to0$ of Section~\ref{sec:truncated} only requires $q\expt<1$. The particular constants $1/4$ in~\eqref{eq:lambda} and $1/2$ in Theorem~\ref{th:truncated} are not intended to be optimal; they provide a convenient margin simultaneously for the CFL and consistency conditions.
\end{remark}

\begin{lemma}[Coincidence of the schemes]\label{lem:coincide}
Let $\sigma_\delta:=\min\{n\in\{0,\dots,N_T\}:\max_K|\tilde v^n_K|>\lambda_\delta\}$, with $\min\emptyset:=N_T+1$, be the first threshold-crossing index. Then $\sigma_\delta$ is a stopping time for the discrete filtration $(\F_{t_n})_n$, and $v^n=\tilde v^n$ for all $n\le\min(\sigma_\delta,N_T)$. In particular, on the event $\{\sigma_\delta=N_T+1\}$, the two schemes coincide at all times.
\end{lemma}
\begin{proof}
$\{\sigma_\delta\le n\}$ is determined by $\tilde v^0,\dots,\tilde v^n$, hence is $\F_{t_n}$-measurable. We have $v^0=\tilde v^0$. If $v^n=\tilde v^n$ and $n<\sigma_\delta$, then $|\tilde v^n_K|\le\lambda_\delta$ for all $K$, hence $S_\delta(\tilde v^n_K)=\tilde v^n_K$, the fluxes and the noise terms of the two schemes coincide at step $n$, and $v^{n+1}=\tilde v^{n+1}$.
Notice that the equality also holds at $n=\sigma_\delta$: the threshold crossing at index $\sigma_\delta$ concerns the value $\tilde v^{\sigma_\delta}$, which has been computed without truncation, and the truncation can be activated, at the earliest, in the update from $\sigma_\delta$ to $\sigma_\delta+1$.
\end{proof}

\begin{remark}
In contrast with \citet{Dotti2024}, no comparison principle is used: the stopping time is defined from the scheme itself, and not from the noise. This is what makes the method applicable to a multiplicative noise depending on $x$ and $u$.
\end{remark}

\section{Uniform moment estimates}\label{sec:moments}

\begin{proposition}[Moments of all orders]\label{prop:moments}
Assume $h\le h_0$. For every even integer $p\ge2$, there is a constant $C_p$ depending only on $p$, $T$, $D_0$ and $\|u_0\|_{L^\infty}$ (and not on $\delta$) such that
\[
\sup_{0\le n\le N_T}\E\sum_{K\in\Tc}|K|\,|\tilde v^n_K|^p\le C_p .
\]
\end{proposition}

\begin{proof}
\emph{Step 1: the deterministic step does not increase convex entropies.} Write $\tilde v^{n+1}=\mathcal H(\tilde v^n)+Y^n$, where $\mathcal H_K(v):=v_K-\frac{\Delta t_n}{|K|}\sum_LA^\delta_{K\to L}(v_K,v_L)$ and $Y^n_K:=\sum_kg_{k,K}(\tilde v^n_K)\Delta\beta^n_k$. By Lemmas~\ref{lem:truncflux} and~\ref{lem:CFL}, $\mathcal H_K$ is nondecreasing in each of its arguments: in $v_L$, $L\neq K$, by monotonicity of the flux; in $v_K$, because its Lipschitz constant in that variable is at most $\Delta t_n|\partial K|L_\delta/|K|\le1$. Moreover $\mathcal H(k,\dots,k)=(k,\dots,k)$ for every constant $k$, since $\sum_LA^\delta_{K\to L}(k,k)=\int_{\partial K}A(S_\delta k)\cdot n\,\dd\sigma=0$. By the classical argument of Crandall and Majda~\citeyearpar{CM1980},
\begin{align*}
|\mathcal H_K(v)-k|&\le\mathcal H_K(v\vee k)-\mathcal H_K(v\wedge k)\\
&=|v_K-k|-\frac{\Delta t_n}{|K|}\sum_L\Big[A^\delta_{K\to L}(v_K\vee k,v_L\vee k)-A^\delta_{K\to L}(v_K\wedge k,v_L\wedge k)\Big].
\end{align*}
Multiplying by $|K|$ and summing over $K$, the flux terms cancel by conservativity, and
\[
\sum_K|K|\,|\mathcal H_K(v)-k|\le\sum_K|K|\,|v_K-k|\qquad\text{for every }k\in\R.
\]
This classical argument yields the discrete entropy inequality for every convex entropy \citep{CM1980}; for completeness, we recall how it follows from the inequality above. Let $\eta(s)=s^p$ and let $M$ bound all the (finitely many) values $|v_K|$, $|\mathcal H_K(v)|$. The function $s\mapsto\frac12\int_{-M}^M|s-k|\,\eta''(k)\,\dd k$ has second derivative $\eta''$ on $(-M,M)$, so that there exist constants $a_M,b_M$ such that
\[
\eta(s)=a_M+b_Ms+\frac12\int_{-M}^M|s-k|\,\eta''(k)\,\dd k,\qquad s\in[-M,M].
\]
Since $\sum_K|K|=1$, the constant term gives the same contribution on both sides; the linear term too, by the conservation of mass $\sum_K|K|\mathcal H_K(v)=\sum_K|K|v_K$. Integrating the Kruzhkov inequality above against $\eta''(k)\,\dd k\ge0$ on $[-M,M]$, we get
\begin{equation}\label{eq:entropy-step}
\sum_K|K|\,\eta(\mathcal H_K(v))\le\sum_K|K|\,\eta(v_K).
\end{equation}

\emph{Step 2: the stochastic step.} Conditionally on $\F_{t_n}$, $x:=\mathcal H_K(\tilde v^n)$ is fixed and $Y^n_K$ is a centred Gaussian variable of variance $s^2:=\Delta t_n\sum_k|g_{k,K}(\tilde v^n_K)|^2\le\Delta t_nD_0(1+|\tilde v^n_K|^2)$. Hence, with $\Delta t_n\le1$ and $(j-1)!!$ the even Gaussian moments,
\[
\E\big[|x+Y^n_K|^p\,\big|\,\F_{t_n}\big]=\sum_{\substack{0\le j\le p\\ j\ \mathrm{even}}}\binom pj(j-1)!!\,x^{p-j}s^j
\le x^p+C_p'\,\Delta t_n\big(1+|x|^p+|\tilde v^n_K|^p\big),
\]
where we used $s^j\le\Delta t_n\,(2D_0)^{j/2}(1+|\tilde v^n_K|^j)$ for $j\ge2$ and Young's inequality $|x|^{p-j}|\tilde v^n_K|^j\le|x|^p+|\tilde v^n_K|^p$.

\emph{Step 3: Grönwall.} Let $e_n:=\E\sum_K|K||\tilde v^n_K|^p$. Multiplying by $|K|$, summing, taking expectations and using~\eqref{eq:entropy-step} (with $|\T^N|=1$),
\[
e_{n+1}\le(1+2C_p'\Delta t_n)\,e_n+C_p'\Delta t_n,
\]
so that $e_n\le e^{2C_p'T}\big(\|u_0\|_{L^\infty}^p+C_p'T\big)=:C_p$, since $e_0\le\|u_0\|^p_{L^\infty}$ by Jensen's inequality.
\end{proof}

\paragraph{Intermediate states and stochastic interpolation.} Following \citet[(4.6), (4.25)--(4.26)]{DV2019}, we denote by $\tilde v^{n+1/2}_K:=\mathcal H_K(\tilde v^n)$ the state of the truncated scheme after the deterministic step, and by
\[
v^\sharp_\delta(x,t):=\tilde v^{n+1/2}_K+\sum_{k\ge1}g_{k,K}(\tilde v^n_K)\big(\beta_k(t)-\beta_k(t_n)\big),\qquad x\in K,\ t\in[t_n,t_{n+1}),
\]
its stochastic interpolation (denoted with a tilde in \citealt{DV2019}), so that $v^\sharp_\delta(x,t_{n+1}^-)=\tilde v^{n+1}_K$. We also write $\tilde v_\delta(x,t)=\tilde v^n_K$ for $x\in K$, $t\in[t_n,t_{n+1})$, and $X_\delta:=v^\sharp_\delta-\tilde v_\delta$. The Young measure associated with the truncated scheme is \citet[(4.31)]{DV2019}
\[
\nu^\delta_{x,t}=\frac{t-t_n}{\Delta t_n}\,\delta_{v^\sharp_\delta(x,t)}+\frac{t_{n+1}-t}{\Delta t_n}\,\delta_{\tilde v_\delta(x,t)},\qquad t\in[t_n,t_{n+1}).
\]

\begin{corollary}[Moments of the intermediate states]\label{cor:moments-ext}
Under the assumptions of Proposition~\ref{prop:moments}, for every even integer $p\ge2$,
\[
\sup_{0\le n<N_T}\E\|\tilde v^{n+1/2}\|_{L^p(\T^N)}^p+\sup_{t\in[0,T]}\E\|v^\sharp_\delta(t)\|_{L^p(\T^N)}^p+\sup_{t\in[0,T]}\E\|X_\delta(t)\|_{L^p(\T^N)}^p\le C_p,
\]
for a constant $C_p$ independent of $\delta$ (possibly larger than in Proposition~\ref{prop:moments}).
\end{corollary}
\begin{proof}
By~\eqref{eq:entropy-step}, $\|\tilde v^{n+1/2}\|_{L^p}\le\|\tilde v^n\|_{L^p}$. For $t\in[t_n,t_{n+1})$ and $x\in K$, conditionally on $\F_{t_n}$, $v^\sharp_\delta(x,t)-\tilde v^{n+1/2}_K$ is a centred Gaussian variable of variance $(t-t_n)G^2_K(\tilde v^n_K)$, so that Step~2 of the proof of Proposition~\ref{prop:moments}, with $t-t_n$ instead of $\Delta t_n$, gives the bound on $v^\sharp_\delta$. Finally $|X_\delta|^p\le2^{p-1}(|v^\sharp_\delta|^p+|\tilde v_\delta|^p)$.
\end{proof}

\begin{lemma}[Moments uniform in time]\label{lem:sup-moments}
Under the assumptions of Proposition~\ref{prop:moments}, for every $p\in[1,+\infty)$, there is a constant $C_p$ independent of $\delta$ such that
\begin{equation}\label{eq:sup-moments}
\E\sup_{t\in[0,T]}\int_{\T^N}\int_\R|\xi|^p\,\dd\nu^\delta_{x,t}(\xi)\,\dd x\le C_p,
\end{equation}
and, if $p\ge2$ is an even integer,
\begin{equation}\label{eq:Ito-correction}
\E\sum_{0\le n<N_T}\Big(\|\tilde v^{n+1}\|_{L^p(\T^N)}^p-\|\tilde v^{n+1/2}\|_{L^p(\T^N)}^p\Big)\le C_p .
\end{equation}
\end{lemma}
\begin{proof}
We follow the proof of \citet[Lemma~7.1]{DV2019}, replacing the bounded noise assumption by the moment estimates above. By Hölder's inequality, it suffices to consider an even integer $p\ge2$. Let $\Gamma^n(x):=G_K^2(\tilde v^n_K)$ and $\gamma^n_k(x):=g_{k,K}(\tilde v^n_K)$ for $x\in K$. By Itô's formula, for $t\in[t_n,t_{n+1})$,
\[
\|v^\sharp_\delta(t)\|_{L^p}^p=\|\tilde v^{n+1/2}\|_{L^p}^p+p\int_{t_n}^t\big\langle(v^\sharp_\delta)^{p-1},\gamma^n_k\big\rangle\,\dd\beta_k(s)+\frac{p(p-1)}2\int_{t_n}^t\big\langle(v^\sharp_\delta)^{p-2},\Gamma^n\big\rangle\,\dd s .
\]
For $0\le m<N_T$, set
\[
d_m:=\|\tilde v^m\|_{L^p}^p-\|\tilde v^{m+1/2}\|_{L^p}^p\ \ge0,
\]
the sign being given by~\eqref{eq:entropy-step}. Let $M$ and $B$ be the processes obtained by concatenating, respectively, the stochastic integrals and the drift terms of the above formula: for $t\in[t_n,t_{n+1})$,
\[
M_t:=p\sum_{m\le n}\int_{t_m}^{t_{m+1}\wedge t}\big\langle(v^\sharp_\delta)^{p-1},\gamma^m_k\big\rangle\,\dd\beta_k(s),\qquad B_t:=\frac{p(p-1)}2\sum_{m\le n}\int_{t_m}^{t_{m+1}\wedge t}\big\langle(v^\sharp_\delta)^{p-2},\Gamma^m\big\rangle\,\dd s .
\]
The concatenated process $M$ is a continuous martingale (its integrand is square integrable, see below), and $B$ is continuous, nonnegative and nondecreasing, since $p$ is even, whereas $v^\sharp_\delta$ is defined separately on each time interval and may have jumps at the grid points induced by the deterministic finite volume step. As $v^\sharp_\delta(t_m)=\tilde v^{m+1/2}$ and $v^\sharp_\delta(t_{m+1}^-)=\tilde v^{m+1}$, Itô's formula on $[t_m,t_{m+1})$ reads
\[
\|\tilde v^{m+1}\|_{L^p}^p=\|\tilde v^m\|_{L^p}^p-d_m+\big(M_{t_{m+1}}-M_{t_m}\big)+\big(B_{t_{m+1}}-B_{t_m}\big).
\]
Summing over $m<n$ and adding Itô's formula on $[t_n,t]$, we obtain the global identity
\begin{equation}\label{eq:global-Ito}
\|v^\sharp_\delta(t)\|_{L^p}^p+\sum_{m=0}^{n}d_m=\|\tilde v^0\|_{L^p}^p+M_t+B_t,\qquad t\in[t_n,t_{n+1}).
\end{equation}
The deterministic steps thus only contribute the nonnegative terms $d_m$ to the left-hand side. Since $\|\tilde v^0\|_{L^p}\le\|u_0\|_{L^\infty}$ by Jensen's inequality, it follows that
\[
\|v^\sharp_\delta(t)\|_{L^p}^p\le\|u_0\|_{L^\infty}^p+M_t+B_t,\qquad t\in[0,T].
\] By $G_K^2(v)\le D_0(1+|v|^2)$ and Young's inequality, $(v^\sharp_\delta)^{p-2}\Gamma^n\le D_0\big(|v^\sharp_\delta|^{p-2}+|v^\sharp_\delta|^{p-2}|\tilde v_\delta|^2\big)\le C_pD_0\big(1+|v^\sharp_\delta|^p+|\tilde v_\delta|^p\big)$, so that, by Proposition~\ref{prop:moments} and Corollary~\ref{cor:moments-ext}, $\E B_T\le C_p$. By the Cauchy--Schwarz inequality and $|\T^N|=1$,
\[
\sum_{k\ge1}\big\langle(v^\sharp_\delta)^{p-1},\gamma^n_k\big\rangle^2\le\int_{\T^N}|v^\sharp_\delta|^{2p-2}\,\Gamma^n\,\dd x\le C_pD_0\Big(1+\|v^\sharp_\delta\|_{L^{2p}}^{2p}+\|\tilde v_\delta\|_{L^{2p}}^{2p}\Big),
\]
where we used Young's inequality in the form $|v^\sharp_\delta|^{2p-2}|\tilde v_\delta|^2\le C_p\big(|v^\sharp_\delta|^{2p}+|\tilde v_\delta|^{2p}\big)$,
so that $\E\langle M\rangle_T\le C_{2p}$, and the Burkholder--Davis--Gundy inequality gives $\E\sup_{t\le T}|M_t|\le C\,(\E\langle M\rangle_T)^{1/2}\le C_p$. Hence $\E\sup_t\|v^\sharp_\delta(t)\|_{L^p}^p\le C_p$. Since
\[
v^\sharp_\delta(t_{n+1}^-)=\tilde v^{n+1},\qquad0\le n<N_T,
\]
and $\|\tilde v^0\|_{L^p}\le\|u_0\|_{L^p}$ by Jensen's inequality, we obtain
\[
\max_{0\le n\le N_T}\|\tilde v^n\|_{L^p(\T^N)}^p\le\max\Big\{\|u_0\|_{L^p(\T^N)}^p,\ \sup_{t\in[0,T]}\|v^\sharp_\delta(t)\|_{L^p(\T^N)}^p\Big\},
\]
hence
\[
\E\sup_{t\in[0,T]}\|\tilde v_\delta(t)\|_{L^p(\T^N)}^p\le C_p .
\]
Moreover, for $t\in[t_n,t_{n+1})$,
\[
\int_\R|\xi|^p\,\dd\nu^\delta_{x,t}(\xi)=\frac{t-t_n}{\Delta t_n}|v^\sharp_\delta(x,t)|^p+\frac{t_{n+1}-t}{\Delta t_n}|\tilde v_\delta(x,t)|^p,
\]
so that
\[
\int_{\T^N}\!\int_\R|\xi|^p\,\dd\nu^\delta_{x,t}(\xi)\,\dd x\le\|v^\sharp_\delta(t)\|_{L^p}^p+\|\tilde v_\delta(t)\|_{L^p}^p,
\]
and~\eqref{eq:sup-moments} follows. Finally, summing Itô's formula over the time intervals (with $t=t_{n+1}^-$) and taking expectations, the martingale terms vanish, and therefore
\[
\E\sum_{n=0}^{N_T-1}\Big(\|\tilde v^{n+1}\|_{L^p}^p-\|\tilde v^{n+1/2}\|_{L^p}^p\Big)=\E B_T\le C_p,
\]
which is~\eqref{eq:Ito-correction}; note that the individual increments need not be nonnegative.
\end{proof}

\begin{remark}\label{rem:sup-moments}
The bound~\eqref{eq:sup-moments}, with the supremum in time \emph{inside} the expectation, is the moment condition \citep[(2.10)]{DV2019} required by the convergence theorem of \citet{DV2018}; it does not follow from Proposition~\ref{prop:moments} alone, which controls $\sup_n\E$. The bound~\eqref{eq:Ito-correction} is the input of \citet[Lemma~7.2]{DV2019} for the kinetic measures.
\end{remark}

\section{The truncation is inactive with high probability}\label{sec:bad}

\begin{proposition}\label{prop:bad}
Under the assumptions of Proposition~\ref{prop:moments}, for every even $p\ge2$,
\[
\P(\sigma_\delta\le N_T)\le\frac{2T\,C_p}{c_1\alpha_N}\,h^{p\expt-\kappa-N}.
\]
In particular, choosing $p>(\kappa+N)/\expt$, $\P(\sigma_\delta\le N_T)\to0$ as $h\to0$.
\end{proposition}
\begin{proof}
By the union bound, Markov's inequality, $|K|\ge\alpha_Nh^N$ and Proposition~\ref{prop:moments},
\[
\P(\sigma_\delta\le N_T)\le\sum_{n=0}^{N_T}\sum_K\P\big(|\tilde v^n_K|>\lambda_\delta\big)\le\sum_{n=0}^{N_T}\frac{1}{\alpha_Nh^N}\,\frac{\E\sum_K|K||\tilde v^n_K|^p}{\lambda_\delta^p}\le(N_T+1)\frac{C_p}{\alpha_Nh^N}h^{p\expt}.
\]
We conclude with $N_T+1\le2T/(c_1h^\kappa)$ for $h$ small.
\end{proof}

\begin{remark}[Why $\Delta t\le c\,h^{1+\gamma}$]
The union bound loses the polynomial factor $N_Th^{-N}$, which is compensated by moments of high order, provided the truncation level grows like a power of $h^{-1}$. The CFL condition at that level then costs the factor $h^{\gamma}$ in~\eqref{eq:dt}. This is consistent with \citet{Dotti2024}, where the condition $\Delta t=o(h)$ is needed for the same reason, and with \citet{BCG2016b,BCC2020}, where $\Delta t=o(h)$ appears for a different reason.
\end{remark}

\section{Convergence of the truncated scheme}\label{sec:truncated}

Throughout this section, $h\le h_0$, so that the CFL condition of Lemma~\ref{lem:CFL} holds, and we use the notation of Section~\ref{sec:moments}. We set
\[
\bar D_0:=D_0(1+C_2),
\]
where $C_2$ is the constant of Proposition~\ref{prop:moments} with $p=2$, so that, for every $n$,
\begin{equation}\label{eq:source-bound}
\E\sum_{K\in\Tc}|K|\,G^2_K(\tilde v^n_K)\le D_0\Big(1+\E\sum_{K\in\Tc}|K|\,|\tilde v^n_K|^2\Big)\le\bar D_0 .
\end{equation}
Test functions $\varphi\in C^\infty_c(\T^N\times\R)$ are always supported in $\T^N\times[-R,R]$ for some $R>0$, and $h$ is so small that $\lambda_\delta>R$.

\subsection{Discrete kinetic formulation}\label{sec:kin}

The truncated scheme is the scheme of \citet{DV2019} associated with the numerical fluxes $A^\delta_{K\to L}$, which are monotone, conservative, globally Lipschitz with constant $L_\delta$, and consistent with $A_\delta=A\circ S_\delta$ (Lemma~\ref{lem:truncflux}). Since $\operatorname{Lip}(A_\delta)=\sup_{|\xi|\le\lambda_\delta}|a(\xi)|\le C_A(1+\lambda_\delta^q)$ by Assumption~\ref{ass:flux}, we may assume, up to enlarging $C_L$, that $\operatorname{Lip}(A_\delta)\le L_\delta$, as in \citet[Remark~3.2]{DV2019}. Set
\[
a_\delta(\xi):=A_\delta'(\xi)=a(\xi)\,\mathbf 1_{|\xi|<\lambda_\delta}\quad(\xi\neq\pm\lambda_\delta),\qquad a^{\delta,*}_{K\to L}(\xi):=|K|L|\,a_\delta(\xi)\cdot n_{K,L},
\]
and define, following \citet[(4.12), (4.16)]{DV2019}, the kinetic numerical fluxes
\[
a^\delta_{K\to L}(\xi,v,w):=a^{\delta,*}_{K\to L}(\xi)\mathbf 1_{\xi<v\wedge w}+\partial_2A^\delta_{K\to L}(v,\xi)\mathbf 1_{v\le\xi\le w}+\partial_1A^\delta_{K\to L}(\xi,w)\mathbf 1_{w\le\xi\le v},
\]
\[
\Phi^\delta_{K\to L}(\xi,v,w):=\int_\xi^{+\infty}a^\delta_{K\to L}(\zeta,v,w)\,\dd\zeta .
\]
We write $a^n_{K\to L}(\xi):=a^\delta_{K\to L}(\xi,\tilde v^n_K,\tilde v^n_L)$, $\Phi^n_{K\to L}(\xi):=\Phi^\delta_{K\to L}(\xi,\tilde v^n_K,\tilde v^n_L)$, $f^n_K(\xi):=\mathbf 1_{\tilde v^n_K>\xi}$, $f^{n+1/2}_K(\xi):=\mathbf 1_{\tilde v^{n+1/2}_K>\xi}$, $\bar f^n_K:=1-f^n_K$, and
\[
m^n_K(\xi):=-\frac1{\Delta t_n}\Big((\tilde v^{n+1/2}_K-\xi)^+-(\tilde v^n_K-\xi)^+\Big)-\frac1{|K|}\sum_{L\in\mathcal N(K)}\Phi^n_{K\to L}(\xi).
\]
The discrete kinetic unknown, the piecewise constant equilibrium function and the kinetic measure are \citet[(4.27), (4.28), (4.32)]{DV2019}
\[
f^\delta(x,t,\xi):=\lambda_n(t)\,\mathbf 1_{v^\sharp_\delta(x,t)>\xi}+\big(1-\lambda_n(t)\big)\mathbf 1_{\tilde v_\delta(x,t)>\xi},\qquad
\mathrm f_\delta(x,t,\xi):=\mathbf 1_{\tilde v_\delta(x,t)>\xi},
\]
\[
\dd m^\delta(x,t,\xi):=\sum_{n,K}\mathbf 1_{K\times[t_n,t_{n+1})}(x,t)\,m^n_K(\xi)\,\dd x\,\dd t\,\dd\xi,
\]
for $t\in[t_n,t_{n+1})$, with $\lambda_n(t):=(t-t_n)/\Delta t_n$. Note that $\nu^\delta=-\partial_\xi f^\delta$ is the Young measure of Section~\ref{sec:moments}.

\begin{proposition}[Discrete estimates]\label{prop:recall}
The truncated scheme has the following properties.
\begin{enumerate}[label=\rm(\alph*)]
\item \emph{Kinetic formulation of the deterministic step.} For all $K$, $n$ and $\xi$,
\[
|K|\big(f^{n+1/2}_K(\xi)-f^n_K(\xi)\big)+\Delta t_n\sum_{L\in\mathcal N(K)}a^n_{K\to L}(\xi)=|K|\,\Delta t_n\,\partial_\xi m^n_K(\xi),
\]
where $m^n_K\ge0$ is compactly supported. Moreover $a^\delta_{K\to L}(\xi,v,v)=a^{\delta,*}_{K\to L}(\xi)\mathbf 1_{v>\xi}$, $a^\delta_{K\to L}(\xi,v,w)=0$ for $\xi\ge v\vee w$, $a^\delta_{K\to L}(\xi,v,w)=-a^\delta_{L\to K}(\xi,w,v)$, and $|a^\delta_{K\to L}|\le L_\delta|K|L|$.
\item \emph{Weak $BV$ estimate.} If $\tilde v^n_K\le\tilde v^n_L$, then
\[
\sup_{\xi\in\R}\big|\Phi^n_{K\to L}(\xi\vee\tilde v^n_K)\big|^2\le2L_\delta|K|L|\int_\R\big(\bar f^n_L-\bar f^n_K\big)\Phi^n_{K\to L}\,\dd\xi .
\]
\item \emph{Dissipation estimate.}
\[
\E\sum_{n=0}^{N_T-1}\Delta t_n\sum_{K\in\Tc}\sum_{L\in\mathcal N(K)}\int_\R\big(\bar f^n_L-\bar f^n_K\big)\Phi^n_{K\to L}\,\dd\xi\le\frac1\theta\Big(\|u_0\|_{L^2(\T^N)}^2+\bar D_0T\Big).
\]
\item \emph{Temporal estimate.}
\[
\E\int_0^T\|X_\delta(t)\|_{L^2(\T^N)}^2\,\dd t\le\Big(\frac1\theta\|u_0\|_{L^2(\T^N)}^2+\bar D_0T\big(1+\tfrac1\theta\big)\Big)\sup_n\Delta t_n .
\]
\item \emph{Entropy balance.} For every even integer $p\ge2$,
\[
\|\tilde v^{n+1/2}\|_{L^p}^p+p(p-1)\Delta t_n\sum_K|K|\int_\R\xi^{p-2}m^n_K(\xi)\,\dd\xi=\|\tilde v^n\|_{L^p}^p .
\]
\item \emph{Discrete kinetic equation.} For $x\in K$, $t\in[t_n,t_{n+1}]$ and $\psi\in C^\infty_c(\R)$,
\begin{multline*}
\langle f^\delta(x,t),\psi\rangle-\langle f^\delta(x,t_n),\psi\rangle=-\frac{t-t_n}{|K|}\int_\R\sum_{L\in\mathcal N(K)}a^n_{K\to L}\psi\,\dd\xi-(t-t_n)\int_\R\partial_\xi\psi\,m^n_K\,\dd\xi\\
+\lambda_n(t)\sum_{k\ge1}\int_{t_n}^tg_{k,K}(\tilde v^n_K)\,\psi\big(v^\sharp_\delta(x,s)\big)\,\dd\beta_k(s)+\frac{\lambda_n(t)}2\int_{t_n}^tG^2_K(\tilde v^n_K)\,\partial_\xi\psi\big(v^\sharp_\delta(x,s)\big)\,\dd s .
\end{multline*}
\end{enumerate}
\end{proposition}

\begin{proof}
Items (a), (b) and (e) concern the deterministic step only. They are \citet[Proposition~4.1, (5.26), (5.6), (5.44), (7.2)]{DV2019}, whose proofs only use the monotonicity, consistency and conservativity of the numerical fluxes, the Lipschitz bound with constant $L_\delta$ in place of $L_A$, and the CFL conditions \citep[(4.14), (5.14), (5.17)]{DV2019}; the latter follow from~\eqref{eq:CFL}, see \citet[proof of Corollary~5.3]{DV2019}. Item (f) is \citet[Proposition~4.3]{DV2019}: it follows from (a) and from Itô's formula applied to $\Psi(v^\sharp_\delta(x,\cdot))$ on $[t_n,t]$, where $\Psi'=\psi$, the integrands being square integrable by Corollary~\ref{cor:moments-ext}.

Items (c) and (d) are the only ones involving the noise. Multiplying (a) by $\xi$ and summing over $K$ and $\xi$ gives $\frac12\|\tilde v^{n+1/2}\|_{L^2}^2+\Delta t_n\sum_K|K|\int m^n_K=\frac12\|\tilde v^n\|_{L^2}^2$ \citep[(5.23)]{DV2019}. Since $\tilde v^{n+1}_K-\tilde v^{n+1/2}_K=\sum_kg_{k,K}(\tilde v^n_K)\Delta\beta^n_k$ is, conditionally on $\F_{t_n}$, centred with variance $\Delta t_nG^2_K(\tilde v^n_K)$, we get
\begin{equation}\label{eq:stoch-energy}
\begin{aligned}
&\E\|\tilde v^{n+1}\|_{L^2}^2=\E\|\tilde v^{n+1/2}\|_{L^2}^2+\E\|\tilde v^{n+1}-\tilde v^{n+1/2}\|_{L^2}^2,\\
&\E\|\tilde v^{n+1}-\tilde v^{n+1/2}\|_{L^2}^2=\Delta t_n\,\E\sum_K|K|G^2_K(\tilde v^n_K)\le\bar D_0\,\Delta t_n,
\end{aligned}
\end{equation}
by~\eqref{eq:source-bound}. This is the energy identity \citep[(5.13)]{DV2019}, with the source term bounded by $\frac12\bar D_0T$ instead of $\frac12D_0T$. The bounded noise assumption \citep[(1.6)]{DV2019} is used in \citet[Section~5]{DV2019} only through the bound \citep[(5.45)]{DV2019} on this source term and through \citet[(5.46)]{DV2019}, which is the second part of~\eqref{eq:stoch-energy}. The remaining arguments of \citet[Section~5]{DV2019} are deterministic and only use the CFL condition. Hence \citet[(5.20)--(5.22)]{DV2019} hold with $D_0$ replaced by $\bar D_0$ and $\|v_\delta(0)\|_{L^2}\le\|u_0\|_{L^2}$; (c) is part of \citet[(5.20)]{DV2019}, and \citet[(5.21)]{DV2019} reads $\E\sum_n\|\tilde v^{n+1/2}-\tilde v^n\|_{L^2}^2\le\theta^{-1}(\|u_0\|_{L^2}^2+\bar D_0T)$. For (d), let $t\in[t_n,t_{n+1})$. Since $\tilde v^{n+1/2}-\tilde v^n$ is $\F_{t_n}$-measurable and $v^\sharp_\delta(t)-\tilde v^{n+1/2}$ is conditionally centred with variance $(t-t_n)G^2_K(\tilde v^n_K)$,
\[
\E\|X_\delta(t)\|_{L^2}^2=\E\|\tilde v^{n+1/2}-\tilde v^n\|_{L^2}^2+(t-t_n)\,\E\sum_K|K|G^2_K(\tilde v^n_K)\le\E\|\tilde v^{n+1/2}-\tilde v^n\|_{L^2}^2+\bar D_0(t-t_n).
\]
Integrating over $[t_n,t_{n+1})$ and summing over $n$ gives (d).
\end{proof}

\begin{remark}[The truncation is invisible to the test functions]\label{rem:invisible}
Even for $|\xi|<\lambda_\delta$, $a^\delta_{K\to L}(\xi,v,w)$ does not coincide in general with the kinetic numerical flux of the original scheme: the last two terms in its definition involve $\partial_2A_{K\to L}(S_\delta(v),\xi)$ and $\partial_1A_{K\to L}(\xi,S_\delta(w))$, and the other argument may be truncated. This plays no role in the analysis: the consistency estimates below only use the properties listed in Proposition~\ref{prop:recall}(a)--(b), and the continuous velocity to which the scheme is consistent is $a_\delta$, which coincides with $a$ on $\operatorname{supp}\varphi$. The limit equation is therefore~\eqref{eq:main} with the flux $A$, and not $A_\delta$.
\end{remark}

\begin{lemma}[Approximate kinetic equation]\label{lem:approx-kin}
For every $\varphi\in C^\infty_c(\T^N\times\R)$ and $t\in[0,T]$, almost surely,
\begin{multline*}
\langle f^\delta(t),\varphi\rangle=\langle f^\delta(0),\varphi\rangle+\int_0^t\langle f^\delta(s),a(\xi)\cdot\nabla_x\varphi\rangle\,\dd s+\sum_{k\ge1}\int_0^t\!\!\int_{\T^N}\!\int_\R g_k(x,\xi)\varphi(x,\xi)\,\dd\nu^\delta_{x,s}(\xi)\,\dd x\,\dd\beta_k(s)\\
+\frac12\int_0^t\!\!\int_{\T^N}\!\int_\R G^2(x,\xi)\partial_\xi\varphi(x,\xi)\,\dd\nu^\delta_{x,s}(\xi)\,\dd x\,\dd s-m^\delta(\partial_\xi\varphi)([0,t])+\varepsilon^\delta(t,\varphi),
\end{multline*}
with $\varepsilon^\delta=\sum_{j=1}^4\varepsilon^\delta_{W,j}-\varepsilon^\delta_{\rm space,0}-\varepsilon^\delta_{\rm space,1}$, where, with $w_n(t):=(t\wedge t_{n+1}-t\wedge t_n)/\Delta t_n\in[0,1]$ and $x\in K$ in the integrands,
\begin{align*}
\varepsilon^\delta_{\rm space,0}(t,\varphi)&:=\int_{\T^N}\int_0^t\!\!\int_\R a(\xi)\cdot\nabla_x\varphi\,\big(f^\delta-\mathrm f_\delta\big)\,\dd\xi\,\dd s\,\dd x,\\
\varepsilon^\delta_{\rm space,1}(t,\varphi)&:=\int_{\T^N}\int_0^t\!\!\int_\R a(\xi)\cdot\nabla_x\varphi\,\mathrm f_\delta\,\dd\xi\,\dd s\,\dd x+\sum_{n}\int_{t\wedge t_n}^{t\wedge t_{n+1}}\sum_K\int_\R\sum_{L\in\mathcal N(K)}a^n_{K\to L}(\xi)\varphi_K(\xi)\,\dd\xi\,\dd s,\\
\varepsilon^\delta_{W,1}(t,\varphi)&:=\sum_n w_n(t)\sum_k\int_{t\wedge t_n}^{t\wedge t_{n+1}}\!\!\int_{\T^N}\big(g_{k,K}(\tilde v_\delta)-g_k(x,\tilde v_\delta)\big)\varphi(x,v^\sharp_\delta)\,\dd x\,\dd\beta_k(s),\\
\varepsilon^\delta_{W,2}(t,\varphi)&:=\sum_n w_n(t)\sum_k\int_{t\wedge t_n}^{t\wedge t_{n+1}}\!\!\int_{\T^N}g_k(x,\tilde v_\delta)\varphi(x,v^\sharp_\delta)\,\dd x\,\dd\beta_k(s)-\sum_k\int_0^t\!\!\int_{\T^N}\!\int_\R g_k\varphi\,\dd\nu^\delta_{x,s}\,\dd x\,\dd\beta_k(s),\\
\varepsilon^\delta_{W,3}(t,\varphi)&:=\frac12\sum_n w_n(t)\int_{t\wedge t_n}^{t\wedge t_{n+1}}\!\!\int_{\T^N}\big(G^2_K(\tilde v_\delta)-G^2(x,\tilde v_\delta)\big)\partial_\xi\varphi(x,v^\sharp_\delta)\,\dd x\,\dd s,\\
\varepsilon^\delta_{W,4}(t,\varphi)&:=\frac12\sum_n w_n(t)\int_{t\wedge t_n}^{t\wedge t_{n+1}}\!\!\int_{\T^N}G^2(x,\tilde v_\delta)\partial_\xi\varphi(x,v^\sharp_\delta)\,\dd x\,\dd s-\frac12\int_0^t\!\!\int_{\T^N}\!\int_\R G^2\partial_\xi\varphi\,\dd\nu^\delta_{x,s}\,\dd x\,\dd s,
\end{align*}
and $\varphi_K(\xi):=\frac1{|K|}\int_K\varphi(x,\xi)\,\dd x$. The process $t\mapsto\varepsilon^\delta(t,\varphi)$ is adapted and almost surely continuous.
\end{lemma}

\begin{proof}
Apply Proposition~\ref{prop:recall}(f) to $\xi\mapsto\varphi(x,\xi)$, integrate over $x\in\T^N$ and sum over the time intervals, as in \citet[proof of Proposition~6.1, (6.12)--(6.15)]{DV2019}. The flux term is rewritten with $a(\xi)\cdot\nabla_x\varphi$ up to $\varepsilon^\delta_{\rm space,0}+\varepsilon^\delta_{\rm space,1}$, and the stochastic terms are rewritten with the Young measure $\nu^\delta$ and the continuous coefficients $g_k$, $G^2$ up to $\sum_j\varepsilon^\delta_{W,j}$; the definitions above are exactly the differences between both sides. Here we used $a_\delta=a$ on $\operatorname{supp}\varphi$.
\end{proof}

\subsection{Space consistency}\label{sec:space}

\begin{lemma}[Space consistency and dependence on $L_\delta$]\label{lem:dependence-L}
For every $\varphi\in C^\infty_c(\T^N\times\R)$ supported in $\T^N\times[-R,R]$,
\begin{align*}
\E\sup_{t\in[0,T]}|\varepsilon^\delta_{\rm space,0}(t,\varphi)|^2&\le T\,C_A^2(1+R^q)^2\|\nabla_x\varphi\|_{L^\infty}^2\Big(\frac1\theta\|u_0\|_{L^2}^2+\bar D_0T\big(1+\tfrac1\theta\big)\Big)\sup_n\Delta t_n,\\
\E\sup_{t\in[0,T]}|\varepsilon^\delta_{\rm space,1}(t,\varphi)|^2&\le\frac{32\,R^2\,T}{\alpha_N^2\,\theta}\,\|\partial_\xi\nabla_x\varphi\|_{L^\infty}^2\Big(\|u_0\|_{L^2}^2+\bar D_0T\Big)\,L_\delta h .
\end{align*}
In particular, the Lipschitz constant $L_\delta$ only enters the consistency estimates through the term $L_\delta h$.
\end{lemma}

\begin{proof}
\emph{First error.} For $t\in[t_n,t_{n+1})$, $f^\delta-\mathrm f_\delta=\lambda_n(t)\big(\mathbf 1_{v^\sharp_\delta>\xi}-\mathbf 1_{\tilde v_\delta>\xi}\big)$, hence $\int_\R|f^\delta-\mathrm f_\delta|\,\dd\xi\le|X_\delta|$. Since $|a(\xi)|\le C_A(1+R^q)$ for $|\xi|\le R$,
\[
\sup_{t\in[0,T]}|\varepsilon^\delta_{\rm space,0}(t,\varphi)|\le C_A(1+R^q)\|\nabla_x\varphi\|_{L^\infty}\int_0^T\|X_\delta(s)\|_{L^1(\T^N)}\,\dd s,
\]
and the first estimate follows from the Cauchy--Schwarz inequality and Proposition~\ref{prop:recall}(d). In \citet[(6.17)]{DV2019}, the corresponding bound carries the factor $L_A^2$, which only comes from the bound $|a(\xi)|\le\operatorname{Lip}(A)\le L_A$; here, the compact support of $\varphi$ in $\xi$ removes it.

\emph{Second error.} Since $\mathrm f_\delta$ is constant equal to $f^n_K$ on $K\times[t_n,t_{n+1})$, the Stokes formula and $\sum_{L}a^{\delta,*}_{K\to L}(\xi)=\int_{\partial K}a_\delta(\xi)\cdot n\,\dd\sigma=0$ give
\[
\int_{\T^N}\int_0^t\!\!\int_\R a(\xi)\cdot\nabla_x\varphi\,\mathrm f_\delta=\sum_n\int_{t\wedge t_n}^{t\wedge t_{n+1}}\sum_K\int_\R\sum_{L\in\mathcal N(K)}a^{\delta,*}_{K\to L}(\xi)\big(\varphi_{K|L}-\varphi_K\big)f^n_K\,\dd\xi\,\dd s,
\]
where $\varphi_{K|L}$ is the mean value of $\varphi$ over $K|L$. By the antisymmetry in (a) and $\varphi_{K|L}=\varphi_{L|K}$, $\sum_K\sum_La^n_{K\to L}\varphi_{K|L}=0$. Hence, with $\gamma_{K,L}:=\varphi_{K|L}-\varphi_K$,
\[
\varepsilon^\delta_{\rm space,1}(t,\varphi)=\sum_n\int_{t\wedge t_n}^{t\wedge t_{n+1}}\sum_K\sum_{L\in\mathcal N(K)}\int_\R\gamma_{K,L}(\xi)\big(a^{\delta,*}_{K\to L}(\xi)f^n_K(\xi)-a^n_{K\to L}(\xi)\big)\,\dd\xi\,\dd s .
\]
If $\tilde v^n_K\le\tilde v^n_L$, the first term in the definition of $a^\delta_{K\to L}$ shows that $a^{\delta,*}_{K\to L}f^n_K-a^n_{K\to L}=-\bar f^n_Ka^n_{K\to L}$. Since $\partial_\xi\Phi^n_{K\to L}=-a^n_{K\to L}$ and $\Phi^n_{K\to L}(\xi)=0$ for $\xi\ge\tilde v^n_K\vee\tilde v^n_L$, an integration by parts gives
\[
\int_\R\gamma_{K,L}\big(a^{\delta,*}_{K\to L}f^n_K-a^n_{K\to L}\big)\,\dd\xi=-\int_\R\gamma_{K,L}'(\xi)\,\Phi^n_{K\to L}(\xi\vee\tilde v^n_K)\,\dd\xi,
\]
and similarly, if $\tilde v^n_L<\tilde v^n_K$, the same quantity is, up to its sign, $\int_\R\gamma_{K,L}'(\xi)\Phi^n_{K\to L}(\xi\wedge\tilde v^n_K)\,\dd\xi$, see \citet[(6.23)--(6.25)]{DV2019}. Since $|\gamma_{K,L}'(\xi)|\le h\|\partial_\xi\nabla_x\varphi\|_{L^\infty}$ and $\gamma_{K,L}'$ vanishes outside $[-R,R]$,
\[
\sup_{t\in[0,T]}|\varepsilon^\delta_{\rm space,1}(t,\varphi)|\le2Rh\,\|\partial_\xi\nabla_x\varphi\|_{L^\infty}\big(B^1+B^2\big),
\]
where
\[
B^1:=\sum_n\Delta t_n\sum_K\sum_{L\in\mathcal N(K)}\mathbf 1_{\tilde v^n_K\le\tilde v^n_L}\sup_\xi|\Phi^n_{K\to L}(\xi\vee\tilde v^n_K)|,
\]
and $B^2$ is the analogous sum over $\tilde v^n_L<\tilde v^n_K$. By the Cauchy--Schwarz inequality, $\sum_L|K|L|=|\partial K|\le|K|/(\alpha_N^2h)$ and Proposition~\ref{prop:recall}(b)--(c),
\[
\E|B^1|^2\le\Big(\sum_n\Delta t_n\sum_K|\partial K|\Big)\,\E\sum_n\Delta t_n\sum_{K,L}\frac{\mathbf 1_{\tilde v^n_K\le\tilde v^n_L}}{|K|L|}\sup_\xi|\Phi^n_{K\to L}(\xi\vee\tilde v^n_K)|^2\le\frac{T}{\alpha_N^2h}\cdot\frac{2L_\delta}\theta\Big(\|u_0\|_{L^2}^2+\bar D_0T\Big),
\]
and $B^2$ satisfies the same bound, using the second dissipation term of \citet[(5.20)]{DV2019}, see \citet[proof of Lemma~6.2]{DV2019}. Combining these bounds with $(B^1+B^2)^2\le2(B^1)^2+2(B^2)^2$ gives the second estimate. The factor $L_\delta$ only comes from Proposition~\ref{prop:recall}(b).
\end{proof}

\subsection{Stochastic consistency under linear growth}\label{sec:LG}

In \citet{DV2019}, the bounded noise assumption \citep[(1.6)]{DV2019} is used in the energy estimates, which have been treated in Proposition~\ref{prop:recall}, in the stochastic consistency estimates of \citet[Lemma~6.3]{DV2019} and in the tightness estimates of \citet[Section~7]{DV2019}. The main difficulty comes from the \emph{mixed terms} in Lemma~\ref{lem:approx-kin}: the noise coefficient is evaluated at $\tilde v_\delta$, which is not bounded, while the test function is evaluated at $v^\sharp_\delta$. They are handled by the following elementary localization lemma, which exploits the compact support of the test functions in the kinetic variable.

\begin{lemma}[Localization]\label{lem:loc}
Let $\psi\in C^1_c(\R)$ with $\psi=0$ outside $[-R,R]$, and let $m\ge0$. For all $a,b\in\R$,
\begin{align*}
(1+|b|^2)^m\,|\psi(a)|&\le2^m(1+R^2)^m\,\|\psi\|_\infty\,(1+|a-b|^2)^m,\\
(1+|b|^2)^m\,|\psi(a)-\psi(b)|&\le2^m(1+R^2)^m\,\|\psi'\|_\infty\,|a-b|\,(1+|a-b|^2)^m .
\end{align*}
\end{lemma}
\begin{proof}
If $|a|>R$ and $|b|>R$, then $\psi(a)=\psi(b)=0$ and both left-hand sides vanish. If $|b|\le R$, then $1+|b|^2\le1+R^2$. If $|a|\le R<|b|$, then $|b|\le R+|a-b|$, hence $1+|b|^2\le2(1+R^2)(1+|a-b|^2)$. We conclude with $|\psi(a)-\psi(b)|\le\|\psi'\|_\infty|a-b|$.
\end{proof}

The second tool controls the oscillations of the stochastic error terms inside the time steps.

\begin{lemma}[Oscillations of martingale terms inside the time steps]\label{lem:osc}
For $0\le n<N_T$, let $(M^n_t)_{t\in[t_n,t_{n+1}]}$ be a continuous martingale with $M^n_{t_n}=0$ and $\langle M^n\rangle_t=\int_{t_n}^tJ(s)\,\dd s$, where $J\ge0$ denotes the density of the quadratic variation, and assume that it satisfies $\sup_{s\in[0,T]}\E J(s)^2\le C_J$. Then
\[
\E\max_{0\le n<N_T}\sup_{t\in[t_n,t_{n+1}]}|M^n_t|^2\le C\big(T\,C_J\sup_n\Delta t_n\big)^{1/2},
\]
where $C$ is a universal constant.
\end{lemma}
\begin{proof}
Let $Y_n:=\sup_{t\in[t_n,t_{n+1}]}|M^n_t|^2$. By the Burkholder--Davis--Gundy inequality of order~$4$ and the Cauchy--Schwarz inequality,
\[
\E Y_n^2\le C\,\E\Big(\int_{t_n}^{t_{n+1}}J(s)\,\dd s\Big)^2\le C\,\Delta t_n\int_{t_n}^{t_{n+1}}\E J(s)^2\,\dd s .
\]
Therefore
\[
\E\max_nY_n\le\Big(\E\max_nY_n^2\Big)^{1/2}\le\Big(\sum_n\E Y_n^2\Big)^{1/2}\le C\Big(\sup_n\Delta t_n\int_0^T\E J(s)^2\,\dd s\Big)^{1/2}.\qedhere
\]
\end{proof}

\begin{remark}
The resulting bound on $\E\sup_t|\varepsilon^\delta(t,\varphi)|^2$ is stronger than what is required in the definition of approximate generalized solutions \citep[Definition~2.6]{DV2019}, where $\sup_t|\varepsilon^\delta(t,\varphi)|\to0$ is only required in probability. We keep the $L^2(\Omega)$ estimate because it follows naturally from the fourth-order Burkholder--Davis--Gundy inequality.
\end{remark}

\begin{proposition}[Stochastic consistency and kinetic measures under linear growth]\label{prop:LG}
Under Assumptions~\ref{ass:flux}--\ref{ass:numflux}:
\begin{enumerate}[label=\rm(\roman*)]
\item for every $r\in[1,+\infty)$, $\E\int_0^T\|X_\delta(t)\|_{L^r(\T^N)}^r\,\dd t\to0$ as $|\delta|\to0$;
\item for every $\varphi\in C^\infty_c(\T^N\times\R)$ and $1\le j\le4$, $\E\sup_{t\in[0,T]}|\varepsilon^\delta_{W,j}(t,\varphi)|^2\le\omega_\varphi(|\delta|)$, where $\omega_\varphi(s)\to0$ as $s\to0$, and $\omega_\varphi$ depends on $\varphi$, $D_0$, $D_1$, $T$, $\theta$, $\|u_0\|_{L^\infty}$ and finitely many constants $C_p$, but neither on $\delta$ nor on $L_\delta$;
\item for every even integer $p\ge2$, $\E\int(1+|\xi|^{p-2})\,\dd m^\delta\le C_p$; in particular, the kinetic measures satisfy the bounds \citep[(2.11)--(2.12)]{DV2019}.
\end{enumerate}
\end{proposition}

\begin{proof}
Throughout the proof, $C$ denotes a constant with the dependence described in~(ii), and $\|g\|$ denotes the $\ell^2$-norm of a sequence $g=(g_k)_{k\ge1}$. We use the bound $\|g(x,v)\|^2=G^2(x,v)\le D_0(1+|v|^2)$, and the cell consistency estimate $\|g_K(\xi)-g(x,\xi)\|^2\le D_1h^2$ for $x\in K$, which only uses~\eqref{eq:noise-reg} (Section~\ref{sec:setting}).

\emph{(i) Convergence of the interpolation.} For $1\le r\le2$, since $|\T^N|=1$, Hölder's inequality gives $\|X_\delta(t)\|_{L^r}^r\le\|X_\delta(t)\|_{L^2}^r$, and then, on $\Omega\times(0,T)$,
\[
\E\int_0^T\|X_\delta(t)\|_{L^r}^r\,\dd t\le T^{1-r/2}\Big(\E\int_0^T\|X_\delta(t)\|_{L^2}^2\,\dd t\Big)^{r/2}\longrightarrow0
\]
by Proposition~\ref{prop:recall}(d). For $r>2$, let $\vartheta:=1/(r-1)\in(0,1)$, so that $\frac1r=\frac\vartheta2+\frac{1-\vartheta}{2r}$. By the interpolation inequality $\|f\|_{L^r}\le\|f\|_{L^2}^\vartheta\|f\|_{L^{2r}}^{1-\vartheta}$ and Hölder's inequality on $\Omega\times(0,T)$ with the exponents $\frac{2(r-1)}r$ and $\frac{2(r-1)}{r-2}$,
\[
\E\int_0^T\|X_\delta\|_{L^r}^r\,\dd t\le\Big(\E\int_0^T\|X_\delta\|_{L^2}^2\,\dd t\Big)^{\frac r{2(r-1)}}\Big(\E\int_0^T\|X_\delta\|_{L^{2r}}^{2r}\,\dd t\Big)^{\frac{r-2}{2(r-1)}} .
\]
The last factor is bounded by Corollary~\ref{cor:moments-ext}, and the first one tends to zero by Proposition~\ref{prop:recall}(d).

\emph{(ii) Stochastic consistency.} Each $\varepsilon^\delta_{W,j}$, $j=1,2$, is decomposed as follows: for $t\in[t_l,t_{l+1})$, $\varepsilon^\delta_{W,j}(t)=\varepsilon^\delta_{W,j}(t_l)+\big(\varepsilon^\delta_{W,j}(t)-\varepsilon^\delta_{W,j}(t_l)\big)$. The sequence $n\mapsto\varepsilon^\delta_{W,j}(t_n)$ is a discrete martingale, estimated by Doob's inequality and Itô's isometry. The increment inside $[t_l,t_{l+1})$ is of the form $w_l(t)M^{l,1}_t-M^{l,2}_t$ (with $M^{l,2}=0$ for $j=1$), with $w_l(t)\in[0,1]$ and two continuous martingales $M^{l,i}$ on $[t_l,t_{l+1}]$; it is estimated by Lemma~\ref{lem:osc}. In each case, Jensen's inequality in $x$ bounds the nonnegative density $J$ of the quadratic variation by $\int_{\T^N}\Sigma(x,s)\,\dd x$, where $\Sigma$ is the $\ell^2$-norm squared of the integrand.
\begin{itemize}[nosep]
\item $\varepsilon^\delta_{W,1}$: $\Sigma=\|g_K(\tilde v_\delta)-g(x,\tilde v_\delta)\|^2|\varphi(x,v^\sharp_\delta)|^2\le D_1h^2\|\varphi\|_\infty^2$. Hence, since $\sup_n\Delta t_n\le1$, $\E\sup_t|\varepsilon^\delta_{W,1}(t,\varphi)|^2\le Ch^2$.
\item $\varepsilon^\delta_{W,2}$: at the grid times, with $\lambda=\lambda_n(s)$, the integrand is
\begin{multline*}
g_k(x,\tilde v_\delta)\varphi(x,v^\sharp_\delta)-\int_\R g_k\varphi\,\dd\nu^\delta_{x,s}=\lambda\big(g_k(x,\tilde v_\delta)-g_k(x,v^\sharp_\delta)\big)\varphi(x,v^\sharp_\delta)\\
+(1-\lambda)g_k(x,\tilde v_\delta)\big(\varphi(x,v^\sharp_\delta)-\varphi(x,\tilde v_\delta)\big).
\end{multline*}
By~\eqref{eq:noise-reg} and~\eqref{eq:H-growth}, the first term has $\ell^2$-norm squared at most $D_1C_H\big(|X_\delta|+|X_\delta|^2\big)\|\varphi\|_\infty^2$. By Lemma~\ref{lem:loc} with $m=\frac12$, the second one has $\ell^2$-norm squared at most $D_0(1+|\tilde v_\delta|^2)|\varphi(x,v^\sharp_\delta)-\varphi(x,\tilde v_\delta)|^2\le2D_0(1+R^2)\|\partial_\xi\varphi\|_\infty^2|X_\delta|^2(1+|X_\delta|^2)$. Hence, by Doob's inequality and Itô's isometry, $\E\max_n|\varepsilon^\delta_{W,2}(t_n)|^2\le4\,\E|\varepsilon^\delta_{W,2}(t_{N_T})|^2\le C\,\E\int_0^T\!\int_{\T^N}(|X_\delta|+|X_\delta|^2+|X_\delta|^4)$, and each of the three terms tends to zero separately by (i), applied with $r=1$, $2$ and $4$. Inside the time steps, Lemma~\ref{lem:loc} with $m=\frac12$ gives $\|g(x,\tilde v_\delta)\|^2|\varphi(x,v^\sharp_\delta)|^2\le2D_0(1+R^2)\|\varphi\|_\infty^2(1+|X_\delta|^2)$, whereas $\int_\R\|g\|^2|\varphi|^2\,\dd\nu^\delta_{x,s}\le D_0(1+R^2)\|\varphi\|_\infty^2$. Thus $J\le C\big(1+\|X_\delta(s)\|_{L^2}^2\big)$, and $\sup_s\E J(s)^2\le C$ by Corollary~\ref{cor:moments-ext}.
\item $\varepsilon^\delta_{W,3}$: we have
\[
|G^2_K(\xi)-G^2(x,\xi)|\le\|g_K(\xi)-g(x,\xi)\|\big(\|g_K(\xi)\|+\|g(x,\xi)\|\big)\le\frac{D_1h}2+h\big(G^2_K(\xi)+G^2(x,\xi)\big),
\]
by Young's inequality $ab\le\frac{a^2}{2h}+\frac{hb^2}2$. At $\xi=\tilde v_\delta$, this is bounded by $Ch(1+|\tilde v_\delta|^2)$, and, by Lemma~\ref{lem:loc} with $m=1$, $(1+|\tilde v_\delta|^2)|\partial_\xi\varphi(x,v^\sharp_\delta)|\le C(1+|X_\delta|^2)$. Since $w_n\in[0,1]$,
\[
\E\sup_t|\varepsilon^\delta_{W,3}|^2\le Ch^2\,\E\Big(\int_0^T\!\!\int_{\T^N}(1+|X_\delta|^2)\Big)^2\le Ch^2\,T\,\E\int_0^T\!\!\int_{\T^N}(1+|X_\delta|^2)^2\le Ch^2,
\]
by Corollary~\ref{cor:moments-ext}.
\item $\varepsilon^\delta_{W,4}$: with $\lambda=\lambda_n(s)$, the integrand, up to the factor $\frac12$, is
\[
\lambda\big(G^2(x,\tilde v_\delta)-G^2(x,v^\sharp_\delta)\big)\partial_\xi\varphi(x,v^\sharp_\delta)+(1-\lambda)G^2(x,\tilde v_\delta)\big(\partial_\xi\varphi(x,v^\sharp_\delta)-\partial_\xi\varphi(x,\tilde v_\delta)\big).
\]
By the Cauchy--Schwarz inequality in $k$,~\eqref{eq:noise-reg},~\eqref{eq:H-growth} and $\sqrt{s+s^2}\le s^{1/2}+s$,
\[
\begin{aligned}
|G^2(x,a)-G^2(x,b)|&\le\|g(x,a)-g(x,b)\|\big(\|g(x,a)\|+\|g(x,b)\|\big)\\
&\le(D_1C_H)^{1/2}\big(|a-b|^{1/2}+|a-b|\big)\big(\|g(x,a)\|+\|g(x,b)\|\big).
\end{aligned}
\] In the first term, the factor $\partial_\xi\varphi(x,v^\sharp_\delta)$ vanishes unless $|v^\sharp_\delta|\le R$: on the support of this term, and only there, we have $v^\sharp_\delta\in[-R,R]$ and $|\tilde v_\delta|\le R+|X_\delta|$, so that, by~\eqref{eq:G2}, the first term is bounded by $C\big(|X_\delta|^{1/2}+|X_\delta|\big)(1+|X_\delta|)$. In the second term, $v^\sharp_\delta$ is not localized, and we use Lemma~\ref{lem:loc} with $m=1$ instead: the second term is bounded by $C|X_\delta|(1+|X_\delta|^2)$. Squaring, and using $s^a\le s+s^6$ for $s\ge0$ and $a\in[1,6]$,
\begin{align*}
\E\sup_t|\varepsilon^\delta_{W,4}|^2&\le T\,\E\int_0^T\!\!\int_{\T^N}C\Big(\big(|X_\delta|+|X_\delta|^2\big)(1+|X_\delta|)^2+|X_\delta|^2(1+|X_\delta|^2)^2\Big)\\
&\le C\,\E\int_0^T\!\!\int_{\T^N}\big(|X_\delta|+|X_\delta|^6\big)\longrightarrow0,
\end{align*}
since each of the two terms tends to zero separately by (i), applied with $r=1$ and $r=6$.
\end{itemize}

\emph{(iii) Kinetic measures.} Let $p\ge2$ be even, so that $\xi^{p-2}=|\xi|^{p-2}$. Summing the entropy balance of Proposition~\ref{prop:recall}(e) over $n$ and taking expectations,
\[
p(p-1)\,\E\int\xi^{p-2}\,\dd m^\delta=\|\tilde v^0\|_{L^p}^p-\E\|\tilde v^{N_T}\|_{L^p}^p+\E\sum_{n=0}^{N_T-1}\Big(\|\tilde v^{n+1}\|_{L^p}^p-\|\tilde v^{n+1/2}\|_{L^p}^p\Big)\le\|u_0\|_{L^\infty}^p+C_p,
\]
by~\eqref{eq:Ito-correction}. With $p=2$ and $p\ge4$, this gives $\E\int(1+|\xi|^{p-2})\,\dd m^\delta\le C_p$, hence \citet[(2.11)]{DV2019} and, by Markov's inequality, $\sup_\delta\E\,m^\delta(\T^N\times[0,T]\times\{|\xi|\ge R\})\le C_4R^{-2}$, which is \citet[(2.12)]{DV2019}.
\end{proof}

\subsection{Convergence}

\begin{theorem}[Convergence of the truncated scheme]\label{th:truncated}
Assume Assumptions~\ref{ass:flux}--\ref{ass:numflux}, and choose $\expt_0:=1/(2q)$ in~\eqref{eq:lambda}. Then there exists a unique solution $u$ to~\eqref{eq:main} with initial datum $u_0$ in the sense of Definition~\ref{def:solution}, and, for every $p\in[1,+\infty)$,
\[
\E\int_0^T\!\!\int_{\T^N}|\tilde v_\delta(x,t)-u(x,t)|^p\,\dd x\,\dd t\xrightarrow[|\delta|\to0]{}0 .
\]
\end{theorem}

\begin{proof}
\emph{Step 1: approximate generalized solutions.} By Lemmas~\ref{lem:approx-kin} and~\ref{lem:dependence-L} and Proposition~\ref{prop:LG}(ii), and since $|\delta|=h$ for $h$ small by~\eqref{eq:dt},
\[
\E\sup_{t\in[0,T]}|\varepsilon^\delta(t,\varphi)|^2\le C(\varphi)\big(\sup_n\Delta t_n+L_\delta h\big)+\omega_\varphi(h).
\]
With the choice~\eqref{eq:lambda} and $\expt_0=1/(2q)$,
\[
q\expt\le\min\{\gamma/4,\,1/2\},
\]
so that both the CFL condition of Lemma~\ref{lem:CFL} and the consistency condition $L_\delta h\to0$ are satisfied: indeed $L_\delta\le C_L(1+h^{-q\expt})$ gives $L_\delta h\le C(h+h^{1-q\expt})\le C(h+h^{1/2})$. Hence $\E\sup_t|\varepsilon^\delta(t,\varphi)|^2\to0$. The moment bound \citep[(2.10)]{DV2019} on the Young measures, which involves a supremum in time inside the expectation, is given by Lemma~\ref{lem:sup-moments}, and the bounds \citep[(2.11)--(2.12)]{DV2019} on the kinetic measures by Proposition~\ref{prop:LG}(iii). Finally, $f^\delta(0)=\mathbf 1_{\tilde v_\delta(0)>\xi}$ converges to the equilibrium function $\mathbf 1_{u_0>\xi}$ in $L^\infty(\T^N\times\R)$-weak-$*$, since $\tilde v_\delta(0)\to u_0$ a.e. \citep[proof of Proposition~6.1]{DV2019}. Hence $(f^\delta)$ is a sequence of approximate generalized solutions in the sense of \citet[Definition~2.6]{DV2019} satisfying \citet[(2.10)--(2.12)]{DV2019}.

\emph{Step 2: existence and convergence of the barycentres.} By \citet[Theorem~4.15]{DV2018}, valid under our assumptions by Proposition~\ref{prop:extended-uniqueness}, there exists a solution $u$ to~\eqref{eq:main} with initial datum $u_0$, unique by Proposition~\ref{prop:extended-uniqueness}. Moreover, the barycentres $z_\delta(x,t):=\int_\R\xi\,\dd\nu^\delta_{x,t}(\xi)$ satisfy, for every $p\in[1,+\infty)$,
\begin{equation}\label{eq:z-convergence}
\E\|z_\delta-u\|_{L^p(\T^N\times(0,T))}^p\longrightarrow0 .
\end{equation}
This conclusion of \citet[Theorem~4.15]{DV2018} holds for every finite $p$: convergence in probability is upgraded to convergence of the $p$-th moment by uniform integrability. Indeed, setting $\mathcal W_\delta:=\|z_\delta-u\|_{L^p(\T^N\times(0,T))}^p$, Lemma~\ref{lem:sup-moments} (with an exponent larger than $pr$) and the moment bounds~(iii) of Definition~\ref{def:solution} for $u$ give $\sup_\delta\E[\mathcal W_\delta^r]<\infty$ for some $r>1$.

\emph{Step 3: from $z_\delta$ to $\tilde v_\delta$.} For $t\in[t_n,t_{n+1})$, $z_\delta=\lambda_n(t)v^\sharp_\delta+(1-\lambda_n(t))\tilde v_\delta$, hence $z_\delta-\tilde v_\delta=\lambda_n(t)X_\delta$ and
\[
\E\|z_\delta-\tilde v_\delta\|_{L^p(\T^N\times(0,T))}^p\le\E\int_0^T\|X_\delta(t)\|_{L^p(\T^N)}^p\,\dd t\longrightarrow0
\]
by Proposition~\ref{prop:LG}(i). Combined with~\eqref{eq:z-convergence}, this proves the result.
\end{proof}

\section{Main result}\label{sec:main}

Combining Theorem~\ref{th:truncated} with Proposition~\ref{prop:bad} and Lemma~\ref{lem:coincide} yields the following main result, which gathers all the conclusions of the paper in a single statement.

\begin{theorem}[Well-posedness and convergence]\label{th:main}
Assume Assumptions~\ref{ass:flux}--\ref{ass:numflux}.
\begin{enumerate}[label=\rm(\alph*)]
\item \emph{Existence and uniqueness.} There exists a unique solution $u$ to~\eqref{eq:main} with initial datum $u_0$, in the sense of Definition~\ref{def:solution}.
\item \emph{Convergence.} Let $v_\delta$ and $\tilde v_\delta$ be the piecewise constant functions associated with the original and the truncated schemes, with $\expt_0=1/(2q)$ in~\eqref{eq:lambda}. Then, for every $p\in[1,+\infty)$,
\[
\E\int_0^T\!\!\int_{\T^N}|\tilde v_\delta-u|^p\,\dd x\,\dd t\xrightarrow[|\delta|\to0]{}0
\qquad\text{and}\qquad
\int_0^T\!\!\int_{\T^N}|v_\delta-u|^p\,\dd x\,\dd t\xrightarrow[|\delta|\to0]{}0\quad\text{in probability}.
\]
\end{enumerate}
\end{theorem}
\begin{proof}
Assertion~(a) and the first convergence in~(b) are given by Theorem~\ref{th:truncated}, uniqueness being Proposition~\ref{prop:extended-uniqueness}. For the second convergence, let
\[
\mathcal E_\delta:=\int_0^T\!\!\int_{\T^N}|v_\delta-u|^p\,\dd x\,\dd t,\qquad\widetilde{\mathcal E}_\delta:=\int_0^T\!\!\int_{\T^N}|\tilde v_\delta-u|^p\,\dd x\,\dd t.
\]
By Lemma~\ref{lem:coincide}, $\mathcal E_\delta=\widetilde{\mathcal E}_\delta$ on $\{\sigma_\delta=N_T+1\}$, so that for every $\eta>0$,
\[
\P(\mathcal E_\delta>\eta)\le\P(\sigma_\delta\le N_T)+\P(\widetilde{\mathcal E}_\delta>\eta)\le\P(\sigma_\delta\le N_T)+\frac{\E\widetilde{\mathcal E}_\delta}{\eta}.
\]
Both terms tend to $0$, by Proposition~\ref{prop:bad} and Theorem~\ref{th:truncated}.
\end{proof}

\begin{remark}[Existence for the Cauchy problem]\label{rem:existence}
In the framework of \citet{DV2018}, uniqueness holds (Proposition~\ref{prop:extended-uniqueness}), and existence is reduced to the construction of a sequence of approximate generalized solutions satisfying the bounds \citep[(2.10)--(2.12)]{DV2019}. These conditions are verified here for the finite volume method under a linearly growing noise (Lemmas~\ref{lem:sup-moments} and~\ref{lem:dependence-L}, Proposition~\ref{prop:LG}), whereas \citet{DV2019} verifies them under a compactly supported noise. Existence results for other notions of solution, whose defining formulations differ from the every-time kinetic formulation of Definition~\ref{def:solution}, are recalled in Section~\ref{sec:intro}; the relevance of an every-time formulation in the stochastic setting is discussed in \citet{Dotti2023}.
\end{remark}

\begin{remark}[Comparison with previous results]
Theorem~\ref{th:main} removes the compact support assumption~(1.4), the boundedness assumption~(1.6), and the bound by one imposed on the modulus appearing in~(1.3) of \citet{DV2019}, so that the noise coefficient only satisfies the linear growth condition, which is the natural assumption for the Cauchy problem, and the global Lipschitz assumption on the flux of \citet{BCG2016a,BCG2016b,BCC2020,FGH2018}, at the price of the condition $\Delta t\le c\,h^{1+\gamma}$, slightly stronger than $\Delta t=O(h)$ in \citet{DV2019} and of the same nature as $\Delta t=o(h)$ in \citet{BCG2016b,BCC2020,Dotti2024}. In contrast with \citet{Dotti2024}, the noise is multiplicative and depends on $x$: no pathwise reduction of~\eqref{eq:main} to a deterministic equation is available.
\end{remark}

\begin{remark}[The truncated scheme as a tamed scheme]
The truncated scheme converges in $L^p(\Omega)$, whereas only convergence in probability is proved for the original scheme. This is reminiscent of the situation for stochastic differential equations with superlinear coefficients, where the explicit Euler scheme may have divergent moments \citep{HJK2011}, while its \emph{tamed} \citep{HJK2012} and \emph{truncated} \citep{Mao2015} versions converge. Whether the moments of the original finite volume scheme can blow up is an open question.
\end{remark}

\section*{Use of generative artificial intelligence}
During the preparation of this manuscript, the author used Microsoft 365 Copilot and Claude (Anthropic) for language editing, suggestions concerning the organization and presentation of author-written material, bibliographic search assistance, and the identification of passages requiring additional verification. The mathematical arguments, statements, references and conclusions were independently verified and revised by the author, who takes full responsibility for the content of the manuscript. No AI-generated scientific claim, proof or numerical result was included without independent verification by the author.

\section*{Statements and Declarations}

\paragraph{Funding.} The author did not receive support from any organization for the submitted work.

\paragraph{Competing interests.} The author has no competing interests to declare that are relevant to the content of this article.

\paragraph{Data availability.} Data sharing is not applicable to this article, as no datasets were generated or analysed during the current study.

\end{document}